\documentclass[12pt]{article}

\usepackage[a4paper,margin=2.9cm]{geometry}
\usepackage{amsmath,amssymb,amsthm,booktabs,array,longtable}
\usepackage{tikz}
\usepackage[colorlinks=true,linkcolor=blue,citecolor=blue,urlcolor=blue]{hyperref}
\usetikzlibrary{patterns}

\newtheorem{theorem}{Theorem}[section]
\newtheorem{proposition}[theorem]{Proposition}
\newtheorem{lemma}[theorem]{Lemma}
\newtheorem{corollary}[theorem]{Corollary}

\theoremstyle{definition}

\newtheorem{remark}[theorem]{Remark}

\newcommand{\Av}{\operatorname{Av}}

\newcommand{\rmin}{\operatorname{rmin}}
\newcommand{\lmin}{\operatorname{lmin}}
\newcommand{\rmax}{\operatorname{rmax}}
\newcommand{\lmax}{\operatorname{lmax}}
\newcommand{\inc}{\operatorname{inc}}
\newcommand{\vdec}{\operatorname{vdec}}
\newcommand{\A}{\mathcal A}

\newcommand{\pattern}[4]{%
  \raisebox{0.5ex}{%
    \begin{tikzpicture}[scale=0.34,baseline=(current bounding box.center),#1]
      \foreach \x/\y in {#4}{\fill[gray!55] (\x,\y) rectangle +(1,1);}
      \draw (0.01,0.01) grid (#2+0.99,#2+0.99);
      \foreach \x/\y in {#3}{\filldraw (\x,\y) circle (5.5pt);}
    \end{tikzpicture}}
}

\newcommand{\patentry}[5]{%
  \pattern{scale=#1}{2}{#2}{#3}\hspace{0.5mm}\allowbreak
}
\newcommand{\proofblock}[1]{%
  \fbox{\parbox{0.68\textwidth}{\centering #1}}%
}
\newcommand{\classstatus}[2]{\if P#2Proved\else\if C#2Conditional\else Open\fi\fi}

\title{Distributions of mesh patterns of short lengths on
132-avoiding permutations}
\author{%
Akyedeli Galehenbek\thanks{School of Mathematics and Statistics, Northwestern
Polytechnical University, Xi'an, China.}
\and Alice L. L. Gao\footnotemark[1]
\and Sergey Kitaev\thanks{Department of Mathematics and Statistics,
University of Strathclyde, Glasgow, United Kingdom.}
\and Ya-Xing Li\footnotemark[1]
\and Yun Li\footnotemark[1]
\and Amirzhan Zhanseitov\footnotemark[2]}

\begin{document}
\maketitle

\begin{abstract}

We study the distributions of all $1024$ mesh patterns of length~$2$
on $132$-avoiding permutations and show that they fall into
exactly $91$ equidistribution classes.
Our proofs use pointwise identities,
an involution on Catalan trees, and recursive generating functions.
We also collect identities valid on arbitrary permutations, which apply
to other host classes.  At the avoidance level, the number of
Wilf-equivalence classes is exactly $23$, by reversal from the
classification of Tannock and Ulfarsson.  We relate this known
classification to the distribution classes and obtain explicit
generating functions for several pattern statistics.
\end{abstract}



\section{Introduction}\label{sec:introduction}

Mesh patterns, introduced by Br\"and\'en and Claesson~\cite{BrCl}, generalize
classical patterns by specifying regions that must contain no entries in a pattern occurrence.  Even  for patterns of length~$2$,  there are $2!\,2^{(2+1)^2}=1024$ distinct mesh patterns.  
This makes mesh patterns of short  lengths a natural setting for studying equidistribution  and Wilf equivalence.
The classification of mesh patterns over all permutations has been studied in
\cite{Hilmarsson2015Wilf,KZ2019,HanZeng2021,FFKLSS2026,SKZ2026,ZZ2026}.
More recently, the classification over alternating permutations~\cite{GKLLZ2026}
has shown that restricting to a particular class of permutations may destroy existing equidistributions while giving rise to new ones.

In this paper, we study mesh patterns of length $2$ over the Catalan
class $\operatorname{Av}(132)$, where $\operatorname{Av}_n(132)$ denotes
the set of $132$-avoiding permutations of length $n$. Specifically,
we determine the number of distinct distributions arising from the
1024 mesh patterns on $\operatorname{Av}_n(132)$. The class of
$132$-avoiding permutations has attracted sustained attention in the
literature; see, for example,
\cite{SimionSchmidt1985,Krattenthaler2001,Reifegerste2003,
ElizaldePak2004,Janson2017,BaiChen2024,ArcherLaudone2025}.

Tannock and Ulfarsson~\cite[Section~5]{TannockUlfarsson2018} classified mesh patterns of length-$2$ over $\Av(231)$ into $23$ Wilf-equivalence classes. By reversal, their classification extends to $\Av(132)$. In contrast, our study concerns the distribution of pattern occurrences rather than just the number of avoiding permutations. We prove that mesh patterns of length~$2$ form exactly $91$
equidistribution classes on $\Av(132)$. This result is not a
formal consequence of the unrestricted classification: an equidistribution
on $S_n$ need not remain an equidistribution after restriction to
$\Av_n(132)$.  We therefore begin only with transformations that preserve
the host class and with pointwise identities, which remain valid after
restriction to any host class.

The paper is organized as follows.  Section~\ref{sec:prelim} establishes the notation, and
Section~\ref{sec:universal} collects pointwise identities
from the literature for later use.  The
equidistribution proofs appear in Section~\ref{sec:tree-mirror}.
Section~\ref{sec:distribution} gives the complete distributional
classification, relates it to the known Wilf classification,
and records consequences for avoidance enumeration.
We finish with questions concerning the
explicit generating functions and occurrence-preserving bijections.

Throughout this paper, for any condition $P$, let $\boldsymbol{1}_P$ equal $1$ if $P$ holds
and $0$ otherwise. Comma-separated conditions in a subscript are
required to hold simultaneously; conditions referring to entries
of an empty block are understood to be false.

\section{Preliminaries}\label{sec:prelim}

For $n\ge0$, let $S_n$ denote  the set of permutations of $[n]:=\{1,2,\ldots,n\}$, where $S_0$ consists of the empty permutation $\varepsilon$.  A permutation $\pi \in S_n$ is said to avoid the pattern $132$ if there do not exist indices  $i<j<k$ such that $\pi_i<\pi_k<\pi_j$.  Let
\[
  \A_n:=\Av_n(132)=\{\pi\in S_n:\pi\text{ avoids }132\},
\] 
and $\A=\bigcup_{n\ge0}\A_n$.
It is well known that $|\A_n|=C_n=\frac1{n+1}\binom{2n}{n}$,
where $C_n$ is the $n$th Catalan number. Its generating function
$C(z)=\sum_{n\geq 0}C_nz^n$ satisfies $C(z)=1+zC(z)^2$.

The {\em standardization} of a sequence of distinct integers of
length $k$ is the permutation of $[k]$ obtained by replacing
the smallest entry by $1$, the second smallest by $2$, and so
on, thus preserving the relative order of the entries.
For example, the standardization of $5836$ is $2413$. Note that every nonempty permutation $\pi\in\mathcal A_n$
admits a unique decomposition $\pi=AnB$, where the
standardizations of $A$ and $B$ belong to $\Av(132)$ and
every entry of $A$ is larger than every entry of $B$.
We use this decomposition in Section~\ref{sec:tree-mirror}
to establish equidistribution results and derive generating
functions.

For a permutation $\pi=\pi_1\pi_2\cdots\pi_n\in S_n$,
an entry $\pi_i$ is called a \emph{left-to-right maximum}
if $\pi_i>\pi_j$ for all $j<i$.
\emph{Left-to-right minimum}, \emph{right-to-left maximum}, and
\emph{right-to-left minimum} are defined analogously.
We denote the numbers of left-to-right maxima, left-to-right minima, right-to-left maxima, and right-to-left minima of $\pi$ by
$\lmax(\pi)$, $ \lmin(\pi)$,  $\rmax(\pi)$, and $\rmin(\pi)$. These  four statistics are defined to be zero on the empty permutation.

A \emph{mesh pattern} of length $k$ is a pair $p=(\tau,R)$,
where $\tau\in S_k$ and $R\subseteq\{0,1,\ldots,k\}^2$.
For each $(i,j)\in R$, the unit square with vertices
$(i,j)$, $(i+1,j)$, $(i,j+1)$, and $(i+1,j+1)$
in the diagram of $\tau$ is shaded.
For example, the mesh pattern
$\pattern{scale=0.6}{2}{1/2,2/1}{0/0,1/1,2/2}$
corresponds to $p=(21,\{(0,0),(1,1),(2,2)\})$.
An occurrence of $p$ in a permutation $\pi$ is a subsequence
of $\pi$ that is order-isomorphic to $\tau$ and such that
none of the corresponding shaded regions contains an entry
of $\pi$.  For instance, the mesh pattern $p$ in the example above
occurs exactly three times in the permutation $\pi=4321$,
namely, as the subsequences $43$, $32$, and $21$. For a mesh pattern $p$, let $p(\pi)$ denote the
number of occurrences of $p$ in $\pi$.

Two mesh patterns $p$ and $p'$ are  \emph{equidistributed} on $\mathcal A$, denoted by
$p\sim_d p'$, if
\[
\sum_{\pi\in\mathcal A_n}q^{p(\pi)}=\sum_{\pi\in\mathcal A_n}q^{p'(\pi)}
\]
for all $n\geq0$. They are said to be \emph{Wilf-equivalent} on $\mathcal A$ if
\[
|\{\pi\in\mathcal A_n:p(\pi)=0\}|
=
|\{\pi\in\mathcal A_n:p'(\pi)=0\}|
\]
for all $n\geq0$.
Clearly, equidistribution implies Wilf equivalence,
but the converse does not hold in general.
Let $D_{132}$ and $W_{132}$ denote the numbers of
equidistribution classes and Wilf-equivalence classes,
respectively, among the $1024$ mesh patterns of length $2$
on $\mathcal A$.

Since $132^{-1}=132$, a permutation $\pi\in S_n$
avoids $132$ if and only if $\pi^{-1}$ avoids $132$.
Thus, the inverse operation is a bijection on $\mathcal A_n$.
Recall that the inverse of a mesh pattern $p=(\tau,R)$
is given by $p^{-1}=(\tau^{-1},R^{-1})$ and $R^{-1}=\{(j,i):(i,j)\in R\}$. Since $p(\pi)=p^{-1}(\pi^{-1})$ for every $\pi\in S_n$, it follows that
$p\sim_d p^{-1}$ on $\mathcal A$.


In addition to inversion, the following lemma provides another way to simplify the equidistribution classification of mesh patterns on $\mathcal A$. It follows from the First Dominating Pattern Rule
of~\cite[Proposition~3.5]{TannockUlfarsson2018}.

\begin{lemma}\label{lem:forced-empty}
Let $\pi\in\mathcal A_n$ and $1\leq i<j\leq n$, then
\begin{enumerate}
\item If $\pi_i<\pi_j$, then the cells $(1,2)$ and $(2,1)$ are empty.
\item If $\pi_i>\pi_j$, then the cell $(0,0)$ is empty.
\end{enumerate}
Consequently, $(12,R)$ and  $(12,R\setminus\{(1,2),(2,1)\})$ have exactly the same occurrences in every member of $\A$, and the analogous
statement for $21$ is obtained by deleting $(0,0)$ from the shading.
\end{lemma}

\begin{proof}
Suppose first that $\pi_i<\pi_j$.  A point in cell $(1,2)$ would give an
index $i<k<j$ with $\pi_i<\pi_j<\pi_k$; the entries
$\pi_i,\pi_k,\pi_j$ would form a $132$-pattern.  A point in cell $(2,1)$
would give $i<j<k$ and $\pi_i<\pi_k<\pi_j$, again producing $132$.

Now suppose that $\pi_i>\pi_j$.  A point in cell $(0,0)$ gives a
$k<i<j$ with $\pi_k<\pi_j<\pi_i$, so
$\pi_k,\pi_i,\pi_j$ form $132$. Thus, in each case, the corresponding cells are necessarily
empty. Adding or removing the shading of these cells
therefore does not affect the set of occurrences.
\end{proof}

\begin{remark}\label{rem:occupancy-certificate}
The forced-empty cells are the only redundant cells.
Indeed, inserting a single point in any other cell of $12$ or $21$
produces a $132$-avoiding permutation.
If two shading sets differ outside the forced-empty cells, inserting
one point in a cell of their symmetric difference yields a selected
pair that is an occurrence of exactly one of the two mesh patterns.
Thus there are exactly $2^7+2^8=384$ classes under equality of occurrence
sets on $\A$.  This is stronger than equality of occurrence counts;
further pointwise identities may therefore merge these classes.
\end{remark}

\section{Pointwise identities valid on every permutation}
\label{sec:universal}

In this section, we collect several known equidistribution
results that will be used in our classification of mesh patterns
on $\A$. These results follow from identities that hold
for all permutations and hence remain valid on $\A$.
The identities appear in the proofs of
\cite[Theorems~3.2, 3.3, 3.7 and~3.8]{GKLLZ2026},
with the first pair also appearing in the proof of
Class~75 in~\cite{FFKLSS2026}.
We omit their proofs.

\begin{theorem}\label{thm:universal}
	For every nonempty permutation $\pi$, the following hold:
	\begin{enumerate}
		\item[(i)]
		The following two mesh patterns have the same number
		of occurrences in $\pi$:
		\[
		\pattern{scale=0.48}{2}{1/1,2/2}{0/1,1/1,2/2}(\pi)
		=
		\pattern{scale=0.48}{2}{1/1,2/2}{0/0,1/0,2/2}(\pi).
		\]
		
		\item[(ii)]
		Each of the following seven mesh patterns occurs
		$\rmin(\pi)-1$ times in $\pi$:
		\[
		\begin{array}{ccccccc}
			\pattern{scale=0.43}{2}{1/1,2/2}{2/1,0/0,1/0,2/0}&
			\pattern{scale=0.43}{2}{1/1,2/2}{1/1,2/1,1/0,2/0}&
			\pattern{scale=0.43}{2}{1/1,2/2}{0/1,2/1,0/0,2/0}&
			\pattern{scale=0.43}{2}{1/1,2/2}{0/1,1/1,2/1,2/0}&
			\pattern{scale=0.43}{2}{1/1,2/2}{2/2,2/1,1/0,2/0}&
			\pattern{scale=0.43}{2}{1/1,2/2}{1/2,1/1,1/0,2/0}&
			\pattern{scale=0.43}{2}{1/1,2/2}{1/2,2/2,1/0,2/0}
		\end{array}
		\]
		
		\item[(iii)]
		Each of the following seven mesh patterns occurs
		once if $\pi_n\neq 1$, and does not occur if $\pi_n=1$:
		\[
		\begin{array}{ccccccc}
			\pattern{scale=0.43}{2}{1/1,2/2}{1/1,2/1,0/0,1/0,2/0}&
			\pattern{scale=0.43}{2}{1/1,2/2}{2/2,2/1,0/0,1/0,2/0}&
			\pattern{scale=0.43}{2}{1/1,2/2}{2/2,1/1,2/1,1/0,2/0}&
			\pattern{scale=0.43}{2}{1/1,2/2}{2/2,0/1,2/1,0/0,2/0}&
			\pattern{scale=0.43}{2}{1/1,2/2}{2/2,0/1,1/1,2/1,2/0}&
			\pattern{scale=0.43}{2}{1/1,2/2}{1/2,1/1,0/0,1/0,2/0}&
			\pattern{scale=0.43}{2}{1/1,2/2}{1/2,2/2,0/0,1/0,2/0}
		\end{array}
		\]
		
		\item[(iv)]
		Each of the following four mesh patterns occurs
		$|\pi|-\lmin(\pi)$ times in $\pi$:
		\[
		\begin{array}{cccc}
			\pattern{scale=0.48}{2}{1/1,2/2}{0/0,1/0}&
			\pattern{scale=0.48}{2}{1/1,2/2}{1/1,1/0}&
			\pattern{scale=0.48}{2}{1/1,2/2}{0/1,1/1}&
			\pattern{scale=0.48}{2}{1/1,2/2}{0/1,0/0}
		\end{array}
		\]
		
		\item[(v)]
		The following four mesh patterns have the same
		number of occurrences in $\pi$, equal to the number
		of right-to-left maxima of $\pi$ that have a smaller
		entry to their left:
		\[
		\begin{array}{cccc}
			\pattern{scale=0.48}{2}{1/1,2/2}{2/2,0/1,1/1}&
			\pattern{scale=0.48}{2}{1/1,2/2}{2/2,0/0,1/0}&
			\pattern{scale=0.48}{2}{1/1,2/2}{2/2,0/1,0/0}&
			\pattern{scale=0.48}{2}{1/1,2/2}{2/2,1/1,1/0}
		\end{array}
		\]
	\end{enumerate}
\end{theorem}

\begin{remark}
	Suppose that two mesh patterns $p$ and $p'$ satisfy
	$p(\pi)=p'(\pi)$ for every permutation $\pi$.
	Then, for any symmetry $g$ of the square, $(gp)(\pi)=(gp')(\pi)$ for every permutation $\pi$.
	Consequently, $gp\sim_d gp'$ on $\mathcal A$,
	even if $g$ does not preserve $\mathcal A$.
\end{remark}

\section{Equidistributions on 132-avoiding permutations}\label{sec:tree-mirror}

We establish the equidistributions used in the classification in
Section~\ref{sec:distribution}. Starting from the decomposition at the
maximum, we compare occurrence counts by tree reflection and direct
counting, derive common bivariate generating functions, and obtain a
recurrence for every mesh pattern of length~$2$. Throughout this section, we write each nonempty $\pi\in\A_n$ as $\pi=A\,n\,B$, where  $a=|A|$ and $b=|B|$. Let $\alpha\in\A_a$ and $\beta\in\A_b$ be the standardizations of $A$
and $B$, respectively. Every entry of $A$ is greater than every entry of
$B$.

\subsection{Tree reflection and direct counting}

We first construct a tree involution that matches occurrence counts for
several groups of patterns. We then treat two further pairs by counting
permutations with each possible number of occurrences.

Using the decomposition, we define a map
$\mu:\A_n\to\A_n$ recursively as follows.
For the empty permutation, let $\mu(\varepsilon)=\varepsilon$.
For a nonempty permutation $\pi$, set
\begin{equation}\label{eq:tree-mirror}
	\mu(\pi)
	=
	\bigl(\mu(\beta)+a\bigr)\,n\,\mu(\alpha),
\end{equation}
where $\mu(\beta)+a$ is obtained by adding $a$
to every entry of $\mu(\beta)$. This map corresponds to left--right reflection of the associated
ordered binary tree.
The binary-tree correspondence and reflection are described
in~\cite[Sections~5--6]{PudwellEtAl2014}.

Let $\inc(\pi)$ be the number of increasing pairs in $\pi$. We also define $\vdec(\pi)$ to be the number
of pairs $i<j$ satisfying $\pi_i>\pi_j$
and $\pi_k<\pi_i$ for all $i<k<j$.
Equivalently,
\[
 \vdec(\pi)=
 \pattern{scale=0.48}{2}{1/2,2/1}{1/2}(\pi).
\]

\begin{theorem}\label{thm:tree-mirror}
The map $\mu$ is an involution on $\A_n$ and, for every $\pi\in\A_n$,
\[
 \inc(\pi)=\vdec(\mu(\pi)).
\]
Consequently, $\pattern{scale=0.5}{2}{1/1,2/2}{}
 \ \sim_d\ 
 \pattern{scale=0.5}{2}{1/2,2/1}{1/2}$ on  $\A$.
\end{theorem}

\begin{proof}
We first prove that $\mu$ is an involution by induction on $n$. By
definition, $\mu(\varepsilon)=\varepsilon$. Let $\pi=A\,n\,B$ with
$n>0$. By induction, $\mu(\beta)\in\A_b$ and $\mu(\alpha)\in\A_a$.
Thus~\eqref{eq:tree-mirror} gives a member of $\A_n$ whose left and
right blocks standardize to $\mu(\beta)$ and $\mu(\alpha)$,
respectively. Applying~\eqref{eq:tree-mirror} again gives $\mu^2(\pi)
 =\bigl(\mu^2(\alpha)+b\bigr)\,n\,\mu^2(\beta)
 =(\alpha+b)\,n\,\beta
 =\pi$, where the second equality follows from the induction hypothesis.

We proceed to prove by induction that $\inc(\pi)=\vdec(\mu(\pi))$. An increasing pair in $\pi$ lies in $A$ or $B$, or ends at $n$.
A decreasing pair joining $A$ to $B$ is blocked by $n$.
The remaining decreasing pairs counted by $\vdec$ lie in one block
or start at $n$. Hence
\begin{align*}
 \inc(\pi)&=\inc(\alpha)+\inc(\beta)+a,\\
 \vdec(\pi)&=\vdec(\alpha)+\vdec(\beta)+b.
\end{align*}
Both counts vanish on $\varepsilon$. For the induction step, the right
block of $\mu(\pi)$ has size $a$. Applying the second recurrence to
$\mu(\pi)$ gives
\begin{align*}
 \vdec(\mu(\pi))
 &=\vdec(\mu(\beta))+\vdec(\mu(\alpha))+a=\inc(\beta)+\inc(\alpha)+a
 =\inc(\pi),
\end{align*}
where the second equality uses the induction hypothesis for $\alpha$
and $\beta$. For each $k$, the involution $\mu$ maps the permutations in
$\A_n$ with $\inc(\pi)=k$ bijectively onto those with $\vdec(\pi)=k$.
\end{proof}

This equidistribution also follows from the correspondence
in~\cite[Theorem~13]{PudwellEtAl2014}. The two mesh patterns correspond
to the left and right combs with three leaves, which reflection exchanges.

\begin{corollary}\label{cor:last-same-shading}
The following four mesh patterns are equidistributed on $\A$.
\[
 \pattern{scale=0.5}{2}{1/1,2/2}{1/2}
 \ \sim_d\ 
 \pattern{scale=0.5}{2}{1/1,2/2}{2/1}
 \ \sim_d\ 
 \pattern{scale=0.5}{2}{1/2,2/1}{1/2}
 \ \sim_d\ 
 \pattern{scale=0.5}{2}{1/2,2/1}{2/1}.
\]
\end{corollary}

\begin{proof}
By Lemma~\ref{lem:forced-empty}, both increasing patterns count all
increasing pairs on $\A$. Theorem~\ref{thm:tree-mirror} gives the
middle equivalence. The two decreasing patterns are inverses of
each other, so inversion gives the last equivalence.
\end{proof}

Combining the involution $\mu$ with recurrences for occurrence counts and
record statistics yields the following equidistributions.

\begin{theorem}\label{thm:further-tree}
The mesh patterns in each of the following six groups are equidistributed
on $\A$.
\[
\begin{array}{@{}c@{\qquad}c@{\qquad}c@{}}
 \pattern{scale=0.5}{2}{1/1,2/2}{0/1}
 \ \sim_d\ \pattern{scale=0.5}{2}{1/2,2/1}{1/2,2/1},&
 \pattern{scale=0.5}{2}{1/1,2/2}{0/2}
 \ \sim_d\ \pattern{scale=0.5}{2}{1/2,2/1}{1/2,2/2},&
 \pattern{scale=0.5}{2}{1/1,2/2}{1/1}
 \ \sim_d\ \pattern{scale=0.5}{2}{1/1,2/2}{2/2}
 \ \sim_d\ \pattern{scale=0.5}{2}{1/2,2/1}{0/1,0/2},\\
 \pattern{scale=0.5}{2}{1/1,2/2}{0/0,0/1}
 \ \sim_d\ \pattern{scale=0.5}{2}{1/2,2/1}{1/1,1/2,2/1},&
 \pattern{scale=0.5}{2}{1/1,2/2}{0/1,1/0,1/1}
 \ \sim_d\ \pattern{scale=0.5}{2}{1/2,2/1}{1/0,1/1,1/2,2/1},&
 \pattern{scale=0.5}{2}{1/1,2/2}{0/1,0/2}
 \ \sim_d\ \pattern{scale=0.5}{2}{1/2,2/1}{1/2,2/1,2/2}.
\end{array}
\]
The inverses of the patterns in each group are also equidistributed on $\A$.
\end{theorem}

\begin{proof}
For any nonempty permutation $\pi\in\A_n$, write
$\pi=A\,n\,B$, where every entry of $A$ is greater
than every entry of $B$, and $\alpha$ and $\beta$
are the standardizations of $A$ and $B$, respectively. Let $a=|A|$ and $b=B$.
Since $n$ is the largest entry, we have
\[
\lmax(\pi)=1+\lmax(\alpha),
\qquad
\rmax(\pi)=1+\rmax(\beta).
\]
Applying the second identity to
$\mu(\pi)=(\mu(\beta)+a)\,n\,\mu(\alpha)$, we obtain
\[
\rmax(\mu(\pi))=1+\rmax(\mu(\alpha)).
\]
Since both statistics vanish on the empty permutation,
induction on $n$ yields
\begin{equation}\label{eq:maxima-mirror}
	\lmax(\pi)=\rmax(\mu(\pi)).
\end{equation}

\smallskip
\noindent\textup{(i)} Let $u_1=\pattern{scale=0.48}{2}{1/1,2/2}{0/1}$ and $u_2=\pattern{scale=0.48}{2}{1/2,2/1}{1/2,2/1}$. It is easy to see that, for either pattern,
occurrences entirely contained in $A$ or $B$
contribute $u_i(\alpha)+u_i(\beta)$, where $i=1,2$.

For $u_1$, since every entry of $A$ is greater
than every entry of $B$, an increasing pair
not contained in either block must be of the
form $(x,n)$, where $x\in A$.
The shaded square $(0,1)$ requires that
$x$ be a left-to-right maximum of $A$.
Therefore,
\begin{equation*}
	u_1(\pi)
	=u_1(\alpha)+u_1(\beta)+\lmax(\alpha).
\end{equation*}

For $u_2$, a decreasing pair with one entry
in $A$ and the other in $B$ cannot form an
occurrence, since $n$ lies in the shaded
square $(1,2)$.
Thus, any remaining occurrence not contained
in either block must be of the form $(n,y)$,
where $y\in B$.
The shaded square $(2,1)$ requires that
$y$ be a right-to-left maximum of $B$.
Hence,
\begin{equation*}
	u_2(\pi)
	=u_2(\alpha)+u_2(\beta)+\rmax(\beta).
\end{equation*}

\smallskip
\noindent\textup{(ii)} Let $v_1=\pattern{scale=0.48}{2}{1/1,2/2}{0/2}$ and  $v_2=\pattern{scale=0.48}{2}{1/2,2/1}{1/2,2/2}$. For $v_1$, the shaded square $(0,2)$ excludes
occurrences entirely contained in $B$, since
$n$ lies in the corresponding shaded region.
Moreover, since every entry of $A$ is greater
than every entry of $B$, no increasing pair
can have one entry in each block.
Thus, the remaining occurrences either lie
entirely in $A$ or are of the form $(x,n)$,
where $x\in A$.
Every such pair $(x,n)$ is an occurrence of $v_1$.
Therefore, $v_1(\pi)=v_1(\alpha)+a$.

For $v_2$, the shaded squares $(2,2)$ and $(1,2)$
exclude occurrences entirely contained in $A$
and those with one entry in each block, respectively.
Thus, the remaining occurrences either lie
entirely in $B$ or are of the form $(n,y)$,
where $y\in B$.
Every such pair $(n,y)$ is an occurrence of $v_2$.
Hence, $v_2(\pi)=v_2(\beta)+b$.

\smallskip
\noindent\textup{(iii)} Let $w_1=\pattern{scale=0.48}{2}{1/1,2/2}{1/1}$, $w_2=\pattern{scale=0.48}{2}{1/1,2/2}{2/2}$, and $w_3=\pattern{scale=0.48}{2}{1/2,2/1}{0/1,0/2}$. We first show that
\begin{equation}\label{eq:w-maxima}
	w_1(\pi)=w_2(\pi)=|\pi|-\rmax(\pi).
\end{equation}
For $w_1$, consider an entry $x$ that is not a
right-to-left maximum. Let $y$ be the first entry
to the right of $x$ that is greater than $x$.
Then $(x,y)$ is an occurrence of $w_1$.
Moreover, no later entry $z>x$ can form another
occurrence with $x$. Indeed, if $z>y$, then
$y$ lies in the shaded square $(1,1)$ of
the pair $(x,z)$. If $x<z<y$, then $x,y,z$
form an occurrence of $132$, a contradiction.
Thus, each entry that is not a right-to-left
maximum contributes exactly one occurrence of $w_1$.

For $w_2$, an occurrence consists of a pair
$(x,y)$, where $y$ is a right-to-left maximum
greater than $x$ and lies to its right.
Such an entry $y$ exists whenever $x$ is not
a right-to-left maximum. Furthermore, there
cannot be two such entries, since they would
form an occurrence of $132$ together with $x$.
Hence, each entry that is not a right-to-left
maximum also contributes exactly one occurrence
of $w_2$, proving~\eqref{eq:w-maxima}.

We now consider $w_3$. The shaded squares
$(0,1)$ and $(0,2)$, together with the
forced-empty square $(0,0)$, require that
the first selected entry be the first entry
of $\pi$. For $\pi=A\,n\,B$, every occurrence
of $w_3$ therefore either lies entirely in
$A$ or consists of the first entry of $\pi$
paired with an entry of $B$.
Since every entry of $A$ is greater than
every entry of $B$, each entry of $B$
contributes one such occurrence. Consequently, $w_3(\pi)=w_3(\alpha)+b$.

On the other hand, by~\eqref{eq:w-maxima}
and $\rmax(\pi)=1+\rmax(\beta)$, we obtain
\[
\begin{aligned}
	w_1(\pi)
	&=|\pi|-\rmax(\pi)=a+b-\rmax(\beta)=w_1(\beta)+a.
\end{aligned}
\]
Thus, $w_1(\pi)=w_1(\beta)+a$ and $w_3(\pi)=w_3(\alpha)+b$.

\smallskip
\noindent\textup{(iv)} Let $f_1=\pattern{scale=0.48}{2}{1/1,2/2}{0/0,0/1}$ and $f_2=\pattern{scale=0.48}{2}{1/2,2/1}{1/1,1/2,2/1}$. For both patterns, occurrences entirely contained in
$A$ or $B$ contribute $f_i(\alpha)+f_i(\beta)$,
where $i=1,2$.

For $f_1$, since every entry of $A$ is greater
than every entry of $B$, an increasing pair
not contained in either block must be of the
form $(x,n)$, where $x\in A$.
The shaded squares $(0,0)$ and $(0,1)$ require
that no entry precede $x$, so $x$ must be the
first entry of $A$.
Thus, there is exactly one such occurrence
if $A$ is nonempty, and none otherwise.
Therefore, $f_1(\pi)
	=f_1(\alpha)+f_1(\beta)+\boldsymbol{1}_{a>0}$. 
	
For $f_2$, a decreasing pair with one entry
in $A$ and the other in $B$ cannot form an
occurrence, since $n$ lies in the shaded
square $(1,2)$.
Thus, any remaining occurrence not contained
in either block must be of the form $(n,y)$,
where $y\in B$.
The shaded squares $(1,1)$ and $(2,1)$ require
that $y$ be the maximum entry of $B$.
Hence, there is exactly one such occurrence
if $B$ is nonempty, and none otherwise.
Consequently, $f_2(\pi)
	=f_2(\alpha)+f_2(\beta)+\boldsymbol{1}_{b>0}$.

\smallskip
\noindent\textup{(v)} Let $g_1=\pattern{scale=0.48}{2}{1/1,2/2}{0/1,1/0,1/1}$ and  $g_2=\pattern{scale=0.48}{2}{1/2,2/1}{1/0,1/1,1/2,2/1}$. For both patterns, occurrences entirely contained in
$A$ or $B$ contribute $g_i(\alpha)+g_i(\beta)$,
where $i=1,2$.

For $g_1$, since every entry of $A$ is greater
than every entry of $B$, an increasing pair
not contained in either block must be of the
form $(x,n)$, where $x\in A$.
The shading in the middle column requires
$x$ to be the last entry of $A$, while the
shaded square $(0,1)$ further requires
$x$ to be the maximum entry of $A$.
Thus, there is exactly one such occurrence
if $A$ is nonempty and its last entry $\alpha_a$ is
its maximum, and none otherwise.
Therefore, $g_1(\pi)=g_1(\alpha)+g_1(\beta)
	+\boldsymbol{1}_{a>0,\,\alpha_a=a}$.

For $g_2$, a decreasing pair with one entry
in $A$ and the other in $B$ cannot form an
occurrence, since $n$ lies in the shaded
middle column.
Thus, any remaining occurrence not contained
in either block must be of the form $(n,y)$,
where $y\in B$.
The shading in the middle column requires
$y$ to be the first entry of $B$, while the
shaded square $(2,1)$ further requires
$y$ to be the maximum entry of $B$.
Hence, there is exactly one such occurrence
if $B$ is nonempty and its first entry $\beta_1$ is
its maximum, and none otherwise.
Consequently, $g_2(\pi)=g_2(\alpha)+g_2(\beta)
	+\boldsymbol{1}_{b>0,\,\beta_1=b}$.

Finally, for any nonempty permutation
$\gamma\in\A$, write $\gamma=C\,m\,D$,
where $m=|\gamma|$.
Then $\gamma_m=m$ if and only if $D$ is empty.
By the definition of $\mu$, this is equivalent
to $\mu(\gamma)$ beginning with $m$.
Therefore,
\begin{equation}\label{eq:boundary-maximum}
	\gamma_{|\gamma|}=|\gamma|
	\quad\Longleftrightarrow\quad
	(\mu(\gamma))_1=|\gamma|.
\end{equation}

\smallskip
\noindent\textup{(vi)} Let $h_1=\pattern{scale=0.48}{2}{1/1,2/2}{0/1,0/2}$ and  $h_2=\pattern{scale=0.48}{2}{1/2,2/1}{1/2,2/1,2/2}$. For $h_1$, the shading requires the first entry
of an increasing pair to be a left-to-right maximum.
Since every entry of $A$ is greater than every entry
of $B$, and $n$ precedes $B$, no occurrence can
involve an entry of $B$.
Thus, every occurrence either lies entirely in $A$
or is of the form $(x,n)$, where $x$ is a
left-to-right maximum of $A$.
Therefore, $h_1(\pi)=h_1(\alpha)+\lmax(\alpha)$.

For $h_2$, the shaded squares $(2,2)$ and $(1,2)$
exclude occurrences entirely contained in $A$
and those with one entry in each block, respectively.
Thus, the remaining occurrences either lie
entirely in $B$ or are of the form $(n,y)$,
where $y\in B$.
The shaded square $(2,1)$ requires that $y$
be a right-to-left maximum of $B$.
Hence, $h_2(\pi)=h_2(\beta)+\rmax(\beta)$.

All the above statistics vanish on the empty permutation.
We prove by induction on $n$ that
$p(\pi)=q(\mu(\pi))$ for every $\pi\in\A_n$ and
\[
(p,q)\in\{(u_1,u_2),(v_1,v_2),(w_1,w_3),
(f_1,f_2),(g_1,g_2),(h_1,h_2)\}.
\]
For $\pi=A\,n\,B$, recall that
$\mu(\pi)=(\mu(\beta)+a)\,n\,\mu(\alpha)$.
For example, the recurrences for $u_1$ and $u_2$ give
\[
\begin{aligned}
	u_2(\mu(\pi))
	&=u_2(\mu(\beta))+u_2(\mu(\alpha))
	+\rmax(\mu(\alpha))=u_1(\beta)+u_1(\alpha)+\lmax(\alpha)=u_1(\pi),
\end{aligned}
\]
where the second equality follows from the induction
hypothesis and~\eqref{eq:maxima-mirror}.
The remaining five identities follow similarly
from their respective recurrences.
Since $\mu$ is a bijection on $\A_n$, the six pairs
of patterns are equidistributed on $\A$.
Together with the pointwise equality of $w_1$ and $w_2$,
taking inverses yields all the remaining
equidistribution relations. \end{proof}

The same involution yields further equidistributions by matching the
recurrences obtained from the placement of occurrences relative to the maximum.

\begin{theorem}\label{thm:additional-tree}
The following pairs are equidistributed on $\A$:
\[
\begin{gathered}
\underbrace{\pattern{scale=0.48}{2}{1/1,2/2}{0/0,0/1,2/2}}_{p_1}
\sim_d
\underbrace{\pattern{scale=0.48}{2}{1/2,2/1}{0/2,1/0,1/1,1/2}}_{q_1}
\sim_d
\underbrace{\pattern{scale=0.48}{2}{1/2,2/1}{0/2,1/1,1/2,2/1}}_{q'_1},
\qquad
\underbrace{\pattern{scale=0.48}{2}{1/1,2/2}{0/2,2/2}}_{p_2}
\sim_d
\underbrace{\pattern{scale=0.48}{2}{1/2,2/1}{0/1,0/2,2/2}}_{q_2},
\qquad
\underbrace{\pattern{scale=0.48}{2}{1/1,2/2}{2/0,2/2}}_{p_3}
\sim_d
\underbrace{\pattern{scale=0.48}{2}{1/2,2/1}{0/1,0/2,1/2}}_{q_3},\\[0.75em]
\underbrace{\pattern{scale=0.48}{2}{1/1,2/2}{0/2,1/1}}_{p_4}
\sim_d
\underbrace{\pattern{scale=0.48}{2}{1/2,2/1}{0/1,1/1,2/2}}_{q_4}
\sim_d
\underbrace{\pattern{scale=0.48}{2}{1/2,2/1}{1/1,1/2,2/2}}_{q'_4},
\qquad
\underbrace{\pattern{scale=0.48}{2}{1/1,2/2}{0/2,2/0,2/2}}_{p_5}
\sim_d
\underbrace{\pattern{scale=0.48}{2}{1/2,2/1}{0/1,0/2,1/2,2/2}}_{q_5}.
\end{gathered}
\]
\end{theorem}

\begin{proof}

As before, write $\pi=A\,n\,B$, where
$a=|A|$ and $b=|B|$, and let $\alpha$ and
$\beta$ be the standardizations of $A$ and $B$,
respectively.
Classifying the occurrences according to their
positions relative to $n$ yields the following
recurrences:
\begin{small}
\begin{align}
	p_1(\pi)&=p_1(\beta)+\boldsymbol{1}_{a>0},&
	q_1(\pi)&=q_1(\alpha)+\boldsymbol{1}_{b>0},&
	q'_1(\pi)&=q'_1(\alpha)+\boldsymbol{1}_{b>0},
	\label{eq:add-1}\\
	p_2(\pi)&=a,&
	q_2(\pi)&=b,
	\label{eq:add-2}\\
	p_3(\pi)&=p_3(\beta)+a\boldsymbol{1}_{b=0},&
	q_3(\pi)&=q_3(\alpha)+b\boldsymbol{1}_{a=0},
	\label{eq:add-3}\\
	p_4(\pi)&=p_4(\alpha)+\rmax(\alpha),&
	q_4(\pi)&=q_4(\beta)+\lmax(\beta),&
	q'_4(\pi)&=q'_4(\beta)+\lmax(\beta),
	\label{eq:add-4}\\
	p_5(\pi)&=a\boldsymbol{1}_{b=0},&
	q_5(\pi)&=b\boldsymbol{1}_{a=0}.
	\label{eq:add-5}
\end{align}
\end{small}

For~\eqref{eq:add-1}, the maximum entry $n$
excludes occurrences of $p_1$ entirely contained
in $A$, while an occurrence ending at $n$
must use the first entry of $A$.
For $q_1$ and $q'_1$, the shading excludes
occurrences entirely contained in $B$ and
pairs joining $A$ to $B$.
An occurrence starting at $n$ must use
the first entry of $B$ for $q_1$ and the
maximum entry of $B$ for $q'_1$.

For~\eqref{eq:add-2}, every entry of $A$
forms an occurrence of $p_2$ with $n$.
For $q_2$, the shading in the left column,
together with the forced-empty square $(0,0)$,
requires the first selected position to be $1$.
The shaded square $(2,2)$ further requires
the second selected entry to lie in $B$.

For~\eqref{eq:add-3}, an occurrence of $p_3$
either lies entirely in $B$ or ends at $n$,
with the latter possible only when $B$ is empty.
Similarly, an occurrence of $q_3$ either lies
entirely in $A$ or starts at $n$, with the
latter possible only when $A$ is empty.

For~\eqref{eq:add-4}, the entries that can
form an occurrence with $n$ are precisely
the right-to-left maxima of $A$ for $p_4$
and the left-to-right maxima of $B$ for
$q_4$ and $q'_4$.

Finally, for~\eqref{eq:add-5}, the shaded squares
allow occurrences of $p_5$ only when $B$ is empty,
in which case each entry of $A$ forms a pair with $n$.
Similarly, occurrences of $q_5$ are possible only
when $A$ is empty, in which case each entry of $B$
forms a pair with $n$.

We prove the identities by induction on $n$.
The case $n=0$ is immediate.
For $\pi=A\,n\,B$, recall that $\mu(\pi)=(\mu(\beta)+a)\,n\,\mu(\alpha)$. By~\eqref{eq:add-1} and the induction hypothesis,
\[
\begin{aligned}
	q_1(\mu(\pi))
	&=q_1(\mu(\beta))+\boldsymbol{1}_{a>0}=p_1(\beta)+\boldsymbol{1}_{a>0}=p_1(\pi).
\end{aligned}
\]
Similarly, using~\eqref{eq:add-4} and
\eqref{eq:maxima-mirror}, we obtain
\[
\begin{aligned}
	q_4(\mu(\pi))
	&=q_4(\mu(\alpha))+\lmax(\mu(\alpha))=p_4(\alpha)+\rmax(\alpha)=p_4(\pi).
\end{aligned}
\]
The same arguments apply to $q'_1$ and $q'_4$.
The remaining identities follow directly from
\eqref{eq:add-2}, \eqref{eq:add-3}, and
\eqref{eq:add-5}.
Since $\mu$ is a bijection on $\A_n$, the
corresponding patterns are equidistributed on $\A$. \end{proof}

The boundary restrictions on occurrences yield recurrences that match under
the involution $\mu$.

\begin{theorem}\label{thm:boundary-tree}
The mesh patterns in each of the following two pairs are equidistributed
on $\A$.
\[
\underbrace{\pattern{scale=0.48}{2}{1/1,2/2}{0/0,0/1,0/2,1/1}}_{p_1}
\sim_d
\underbrace{\pattern{scale=0.48}{2}{1/2,2/1}{0/1,0/2,1/0,2/0,2/2}}_{p_2},
\qquad
\underbrace{\pattern{scale=0.48}{2}{1/1,2/2}{0/0,1/0,1/1,2/0}}_{q_1}
\sim_d
\underbrace{\pattern{scale=0.48}{2}{1/2,2/1}{0/1,0/2,1/0,1/1,1/2}}_{q_2}.
\]
\end{theorem}

\begin{proof}
As in the preceding proof, write a nonempty $\pi\in\A_n$ as
$\pi=A\,n\,B$, where $a=|A|$, $b=|B|$, and $\alpha$ and $\beta$ are
the standardizations of $A$ and $B$, respectively.

An occurrence of $p_1$ starts at the first entry and, by the argument
for~\eqref{eq:w-maxima}, must end at the first later entry larger than it.
Such an entry exists exactly when $a>0$. An occurrence of $p_2$ also starts
at the first entry. The shaded cells $(1,0)$ and $(2,0)$ force its second entry to be
the minimum of the remaining entries. This pair is admissible when $b>0$.
When $b=0$, the final maximum lies in the shaded cell $(2,2)$ of any
decreasing pair starting at the first entry. Hence $p_1(\pi)=\boldsymbol 1_{a>0}$ and $p_2(\pi)=\boldsymbol 1_{b>0}$. Since $\mu$ interchanges the two blocks, $p_1(\pi)=p_2(\mu(\pi))$.

As $q_1=p_1^{-1}$, we have $q_1(\pi)=p_1(\pi^{-1})=\boldsymbol 1_{\pi_n\ne1}$.
For $b>0$, this indicator equals $q_1(\beta)$, since $B$ contains the minimum.
For $b=0$, it equals $\boldsymbol 1_{a>0}$, since $\pi_n=n$.
For $q_2$, occurrences internal to $A$ are preserved, whereas $n$ blocks
those internal to $B$ and those joining $A$ to $B$. An occurrence starting
at $n$ requires $A$ to be empty and uses the first entry of $B$.
Thus $q_1(\pi)=q_1(\beta)+\boldsymbol 1_{b=0,\,a>0}$ and  $q_2(\pi)=q_2(\alpha)+\boldsymbol 1_{a=0,\,b>0}$.
All four counts vanish on the empty permutation. Applying the recurrence for
$q_2$ to $\mu(\pi)$ gives
$q_2(\mu(\pi))=q_2(\mu(\beta))+\boldsymbol 1_{b=0,\,a>0}$, so induction
on $n$ yields $q_1(\pi)=q_2(\mu(\pi))$. Since $\mu$ is a bijection on each
$\A_n$, these identities yield both equidistributions.
\end{proof}

The same decomposition yields further equidistributions via the
involution $\mu$ and the Catalan recurrence.

\begin{theorem}\label{thm:root-tree}
The mesh patterns in each of the following four groups are equidistributed
on $\A$.
\begin{gather*}
\underbrace{\pattern{scale=0.46}{2}{1/1,2/2}{0/1,0/2,1/1,2/0,2/2}}_{p_1}
\sim_d
\underbrace{\pattern{scale=0.46}{2}{1/1,2/2}{0/0,0/1,0/2,2/0,2/2}}_{p_2}
\sim_d
\underbrace{\pattern{scale=0.46}{2}{1/2,2/1}{0/1,0/2,1/0,1/2,2/0,2/2}}_{p_3}
\sim_d
\underbrace{\pattern{scale=0.46}{2}{1/1,2/2}{0/0,0/1,0/2,1/1,2/2}}_{p_4}
\sim_d
\underbrace{\pattern{scale=0.46}{2}{1/2,2/1}{0/2,1/1,1/2,2/0,2/1,2/2}}_{p_5}
,\\[0.5em]
\underbrace{\pattern{scale=0.46}{2}{1/1,2/2}{0/0,0/1,0/2,1/0,1/1}}_{q_1}
\sim_d
\underbrace{\pattern{scale=0.46}{2}{1/2,2/1}{0/1,0/2,1/0,2/0,2/1,2/2}}_{q_2}
,\qquad
\underbrace{\pattern{scale=0.46}{2}{1/1,2/2}{0/1,1/0,1/1,2/0,2/2}}_{r_1}
\sim_d
\underbrace{\pattern{scale=0.46}{2}{1/2,2/1}{0/1,0/2,1/0,1/1,1/2,2/1}}_{r_2}
,\qquad
\underbrace{\pattern{scale=0.46}{2}{1/1,2/2}{0/1,0/2,1/0,1/1,2/2}}_{s_1}
\sim_d
\underbrace{\pattern{scale=0.46}{2}{1/2,2/1}{0/2,1/0,1/1,1/2,2/1,2/2}}_{s_2}
.
\end{gather*}
\end{theorem}

\begin{proof}
As in the preceding proof, write a nonempty $\pi\in\A_n$ as
$\pi=A\,n\,B$, with $a=|A|$, $b=|B|$, and standardizations $\alpha$
and $\beta$, respectively. All the statistics vanish on the empty
permutation.

\smallskip
\noindent\textup{(i)} For each $p_i$, every cell in the top row is either
shaded or forced empty by Lemma~\ref{lem:forced-empty}, so every occurrence
contains $n$. For $p_1$ and $p_2$, cell $(2,0)$ forces
$B=\varepsilon$, and the partner of $n$ is the maximum or the first entry
of $A$, respectively. For $p_3$, cell $(0,1)$ forces $A=\varepsilon$,
and the shaded bottom cells select the minimum of $B$. For $p_4$ and
$p_5$, the partner of $n$ is the first entry of $A$ or the last entry of
$B$, respectively, and must be the maximum of its block. Hence
\begin{align}
 p_1(\pi)=p_2(\pi)&=\boldsymbol 1_{a>0,\,b=0},&
 p_3(\pi)&=\boldsymbol 1_{a=0,\,b>0},\nonumber \\
 p_4(\pi)&=\boldsymbol 1_{a>0,\,\alpha_1=a},&
 p_5(\pi)&=\boldsymbol 1_{b>0,\,\beta_b=b}.\nonumber
\end{align}
Since $\mu$ exchanges the blocks, $p_1(\pi)=p_2(\pi)=p_3(\mu(\pi))$.
Applying~\eqref{eq:boundary-maximum} to $\mu(\alpha)$ also gives
$p_4(\pi)=p_5(\mu(\pi))$.

For $n\geq 2$, we have $p_1(\pi)=1$ if and only if
$B=\varepsilon$. In this case, $\pi=\alpha\,n$ with
$\alpha\in\A_{n-1}$, so there are exactly $C_{n-1}$
such permutations.
For $p_4$, we have $p_4(\pi)=1$ if and only if
$a>0$ and $\alpha$ begins with its maximum.
For each $1\leq a\leq n-1$, there are $C_{a-1}$
choices for $\alpha$, since deleting its first entry
gives an arbitrary permutation in $\A_{a-1}$,
and $C_{n-1-a}$ choices for $\beta$.
Hence, by the Catalan recurrence,
\[
\#\{\pi\in\A_n:p_4(\pi)=1\}
=\sum_{a=1}^{n-1}C_{a-1}C_{n-1-a}
=C_{n-1}.
\]
Both indicators vanish for $n=0,1$, so $p_1\sim_d p_4$.

\smallskip
\noindent\textup{(ii)} 
For $q_1$, the shaded square $(0,2)$ excludes
occurrences entirely contained in $B$, since
$n$ lies above and to the left of any such pair.
No increasing pair joins $A$ to $B$, while
occurrences entirely contained in $A$ are preserved
because the rightmost column is unshaded.
For an occurrence ending at $n$, the shading requires
the two selected entries to occupy the first two positions.
Thus, exactly one such occurrence exists if and only if $a=1$.
For $q_2$, the shaded left and right columns, together with the
forced-empty cell $(0,0)$, require the first and last entries of $\pi$.
The shaded bottom cells force the latter entry to be $1$. Hence
\begin{equation}\label{eq:root-v}
 q_1(\pi)=q_1(\alpha)+\boldsymbol 1_{a=1},
 \qquad q_2(\pi)=\boldsymbol 1_{b>0,\,\beta_b=1}.
\end{equation}
By~\eqref{eq:root-v}, $q_2(\sigma)=1$ precisely when $\sigma$ has length
at least two and ends in $1$. By~\eqref{eq:tree-mirror}, the right block
of $\mu(\pi)$ is $\mu(\alpha)$. If $a\geq 2$, then $\mu(\pi)$ and
$\mu(\alpha)$ have the same last entry, so their $q_2$ counts agree.
If $a=0$, both counts vanish because $\mu(\alpha)$ is empty and
$\mu(\pi)$ ends with its maximum. If $a=1$, the right block is the
singleton $1$, so $q_2(\mu(\pi))=1$ and $q_2(\mu(\alpha))=0$. Thus $q_2(\mu(\pi))=q_2(\mu(\alpha))+\boldsymbol{1}_{a=1}$. This is the same recurrence as for $q_1$ in~\eqref{eq:root-v}.
Since both counts vanish on the empty permutation, induction on $n$
gives $q_2(\mu(\pi))=q_1(\pi)$.

\smallskip
\noindent\textup{(iii)} For $r_1$, the maximum excludes pairs in $A$,
and an occurrence ending at $n$ requires $B=\varepsilon$ and pairs
$n$ with the last entry of $A$, which must be its maximum. For $r_2$,
the maximum excludes pairs in $B$ and pairs joining the blocks.
An occurrence starting at $n$ requires $A=\varepsilon$ and pairs
$n$ with the first entry of $B$, which must be its maximum. Thus
\begin{equation*}
\begin{aligned}
 r_1(\pi)&=r_1(\beta)+\boldsymbol 1_{b=0,\,a>0,\,\alpha_a=a},\\
 r_2(\pi)&=r_2(\alpha)+\boldsymbol 1_{a=0,\,b>0,\,\beta_1=b}.
\end{aligned}
\end{equation*}
By~\eqref{eq:boundary-maximum}, these recurrences agree under $\mu$.
Induction on $n$ gives $r_1(\pi)=r_2(\mu(\pi))$.

\smallskip
\noindent\textup{(iv)} 
For $s_1$ and $s_2$, the shaded squares in the top row
require every occurrence to contain $n$.
For $s_1$, the partner of $n$ must be the last entry
of $A$, which must also be its maximum.
For $s_2$, the partner of $n$ must be the first entry
of $B$, which must also be its maximum.
Therefore, $s_1(\pi)=\boldsymbol{1}_{a>0,\,\alpha_a=a}$ and $s_2(\pi)=\boldsymbol{1}_{b>0,\,\beta_1=b}$. Equation~\eqref{eq:boundary-maximum} gives $s_1(\pi)=s_2(\mu(\pi))$.
Since $\mu$ is a bijection on each $\A_n$, these identities and the
Catalan count in \textup{(i)} establish equidistribution within each group.
\end{proof}

For the next two pairs, the decomposition at the maximum gives a direct
count of the permutations with each possible number of occurrences.

\begin{theorem}\label{thm:root-fibres}
On $\A$ the following distributional equivalences hold:
\[
\underbrace{\pattern{scale=0.48}{2}{1/1,2/2}{0/0,0/2,2/0,2/2}}_{p_1}
\sim_d
\underbrace{\pattern{scale=0.48}{2}{1/2,2/1}{0/1,0/2,1/0,1/2,2/2}}_{p_2},
\qquad
\underbrace{\pattern{scale=0.48}{2}{1/2,2/1}{0/1,0/2,1/0,1/1,1/2,2/0}}_{q_1}
\sim_d
\underbrace{\pattern{scale=0.48}{2}{1/2,2/1}{0/1,0/2,1/0,1/1,2/0,2/2}}_{q_2}.
\]
\end{theorem}

\begin{proof}
As above, use the decomposition $\pi=A\,n\,B$ for nonempty
$\pi\in\A_n$, with lengths $a,b$ and standardizations $\alpha,\beta$.

\smallskip
\noindent\textup{(i)} 
For $p_1$ and $p_2$, the shaded squares in the top row
require every occurrence to contain $n$.
For $p_1$, the shaded square $(2,0)$ requires
$B=\varepsilon$, while $(0,0)$ requires the
partner of $n$ to be a left-to-right minimum of $A$.
Similarly, for $p_2$, the shaded square $(0,1)$
requires $A=\varepsilon$, while $(1,0)$ requires
the partner of $n$ to be a left-to-right minimum of $B$.
Hence, $p_1(\pi)=\boldsymbol 1_{b=0}\lmin(\alpha)$ and $p_2(\pi)=\boldsymbol 1_{a=0}\lmin(\beta)$.

For $n\geq 2$ and $k>0$, we have $p_1(\pi)=k$
if and only if $B=\varepsilon$ and $\lmin(\alpha)=k$.
Similarly, $p_2(\pi)=k$ if and only if
$A=\varepsilon$ and $\lmin(\beta)=k$.
Thus, in both cases, the number of such permutations
equals the number of permutations in $\A_{n-1}$
with exactly $k$ left-to-right minima.
Since $|\A_n|=C_n$, their zero counts also agree.
The cases $n=0,1$ are immediate.
Thus, $p_1\sim_d p_2$ on $\A$.

\smallskip
\noindent\textup{(ii)} 
For $q_1$, occurrences entirely contained in $A$
are preserved when $B=\varepsilon$, while the maximum
entry $n$ excludes occurrences entirely contained in
$B$ and those joining $A$ to $B$.
An occurrence starting at $n$ is possible only when
$A=\varepsilon$, in which case its partner must be
the first entry of $B$, which must also be its minimum.
For $q_2$, the maximum entry $n$ excludes occurrences
entirely contained in either block.
The shading requires the first selected entry to be
the first entry of $\pi$, and the second to be
the first entry of $B$, which must also be its minimum.
If $A$ is nonempty, the shaded square $(1,1)$ further
requires its first entry to be the minimum of $A$.
Thus,
\begin{align}
 q_1(\pi)&=\boldsymbol 1_{b=0}q_1(\alpha)
 +\boldsymbol 1_{a=0,\,b>0,\,\beta_1=1},\notag\\
 q_2(\pi)&=\boldsymbol 1_{b>0,\,\beta_1=1,\,(a=0\text{ or }\alpha_1=1)}.\nonumber
 \label{eq:root-fibre-binary}
\end{align}
The formula for $q_2$ shows that it takes only
the values $0$ and $1$.
For $q_1$, the first term in its recurrence
vanishes when $b>0$, while the second vanishes
when $b=0$.
Since $q_1(\varepsilon)=0$, induction on $n$
shows that $q_1$ also takes only the values
$0$ and $1$.
Recall that a $132$-avoiding permutation beginning
with $1$ must be increasing, since any subsequent
descent would form a $132$-pattern with $1$.

For $n\geq 2$, it follows readily from the recurrence
that $q_1(\pi)=1$ if and only if
\[
\pi=m\,1\,2\cdots(m-1)\,(m+1)\cdots n,
\qquad 2\leq m\leq n.
\]
Hence, there are exactly $n-1$ such permutations in $\A_n$.
For $q_2$, we have $q_2(\pi)=1$ precisely when
$B$ is nonempty and both $A$ and $B$ are increasing.
Each decomposition with $a+b=n-1$ and $b>0$
determines a unique such permutation.
Thus, both statistics take the value $1$ on exactly
$n-1$ permutations in $\A_n$.
Since both are indicator statistics, they are
equidistributed. All four statistics vanish for
$n=0,1$, completing the proof of both
equidistribution relations.
\end{proof}

\subsection{Bivariate generating functions}

We use the decomposition at the maximum to obtain a common bivariate
generating function for each of six pairs of mesh patterns. The two
variables mark permutation length and the number of occurrences.

An entry of a permutation is a \emph{separator} if every earlier
entry is smaller and every later entry is larger. A separator is precisely a {\em strict fixed point} (also called a {\em strong fixed point} in the literature) \cite{KZ2019}. Write $e(\gamma)$ for the number of separators of $\gamma$, with $e(\varepsilon)=0$.

\begin{theorem}[Equidistributions via generating functions]\label{thm:catalan-bridges}
The mesh patterns in each of the following two pairs are equidistributed
on $\A$.
\[
\underbrace{\pattern{scale=0.48}{2}{1/1,2/2}{0/1,1/0,2/2}}_{p_1}
\sim_d
\underbrace{\pattern{scale=0.48}{2}{1/2,2/1}{0/1,1/1,1/2,2/0}}_{p_2},
\qquad
\underbrace{\pattern{scale=0.48}{2}{1/2,2/1}{0/2,2/0,2/2}}_{q_1}
\sim_d
\underbrace{\pattern{scale=0.48}{2}{1/2,2/1}{1/2,2/0,2/2}}_{q_2}.
\]
\end{theorem}

\begin{proof}
As in the preceding proofs, write a nonempty $\pi\in\A_n$ as
$\pi=A\,n\,B$, with lengths $a,b$ and standardizations $\alpha,\beta$.

\smallskip
\noindent\textup{(i)} We first derive a recurrence for $e$.
When $B$ is nonempty, $n$ and the entries of $A$ precede smaller entries,
while every entry of $B$ follows $n$. When $B$ is empty, the separators
are $n$ and those already present in $A$. Thus
\begin{equation}\label{eq:separator-recurrence}
 e(\pi)=\boldsymbol 1_{b=0}\bigl(e(\alpha)+1\bigr).
\end{equation}
For $p_1$, cell $(2,2)$ excludes occurrences within $A$, and the cells
$(0,1)$ and $(1,0)$ pair $n$ with a separator of $A$. Occurrences within
$B$ are retained. For $p_2$, occurrences within $B$ are retained and
those within $A$ survive exactly when $B$ is empty. Cell $(1,2)$
excludes pairs joining the blocks. A pair starting at $n$ requires
$A=\varepsilon$ by cell $(0,1)$ and uses a separator of $B$ by
cells $(1,1)$ and $(2,0)$. Hence
\begin{align}
 p_1(\pi)&=p_1(\beta)+e(\alpha),\notag \\
 p_2(\pi)&=p_2(\beta)+\boldsymbol 1_{b=0}p_2(\alpha)
                  +\boldsymbol 1_{a=0}e(\beta).\notag
\end{align}

For $p\in\{e,p_1,p_2,p_2+e\}$, define
\[
F_p(z,t)=\sum_{n\geq 0}\sum_{\pi\in\A_n}
z^nt^{p(\pi)},
\]
where $z$ marks the length and $t$ marks the
value of $p$. For simplicity, we write
$F_p=F_p(z,t)$.
The recurrences for $e$ and $p_1$ give
\begin{align}
	F_e&=1+ztF_e+zC(z)(C(z)-1),\label{eq:gf-e}\\
	F_{p_1}&=1+zF_eF_{p_1}.\label{eq:gf-p1}
\end{align}
For $p_2$, we distinguish three cases.
If $B=\varepsilon$, then $p_2(\pi)=p_2(\alpha)$,
giving a contribution of $zF_{p_2}$.
If both $A$ and $B$ are nonempty, then
$p_2(\pi)=p_2(\beta)$, contributing
$z(C(z)-1)(F_{p_2}-1)$.
Finally, if $A=\varepsilon$ and $B\neq\varepsilon$,
then $p_2(\pi)=p_2(\beta)+e(\beta)$,
giving a contribution of $z(F_{p_2+e}-1)$.
For $p_2+e$, the contributions are the same
except when $b=0$, since $p_2(\pi)+e(\pi)=p_2(\alpha)+e(\alpha)+1$. Thus,
\begin{align}
	F_{p_2}
	&=1+zF_{p_2}
	+z(C(z)-1)(F_{p_2}-1)
	+z(F_{p_2+e}-1),\label{eq:gf-p2}\\
	F_{p_2+e}
	&=1+ztF_{p_2+e}
	+z(C(z)-1)(F_{p_2}-1)
	+z(F_{p_2+e}-1).\label{eq:gf-p2e}
\end{align}
Subtracting \eqref{eq:gf-p2} from \eqref{eq:gf-p2e}
and rearranging, we obtain
\begin{equation}\label{eq:gf-relation}
	(1-zt)F_{p_2+e}=(1-z)F_{p_2}.
\end{equation}
Rearranging \eqref{eq:gf-p2} also gives $(1-zC(z))(F_{p_2}-1)=zF_{p_2+e}$. Since $(1-zC(z))^{-1}=C(z)$, we obtain
\begin{equation}\label{eq:gf-p2-aux}
	F_{p_2}=1+zC(z)F_{p_2+e}.
\end{equation}
Moreover, by~\eqref{eq:gf-e} and
$1+zC(z)(C(z)-1)=C(z)(1-z)$, we have
\begin{equation}\label{eq:gf-e-explicit}
	F_e=\frac{C(z)(1-z)}{1-zt}.
\end{equation}
Substituting
$F_{p_2+e}=\frac{1-z}{1-zt}F_{p_2}$
from~\eqref{eq:gf-relation} into
\eqref{eq:gf-p2-aux}, we obtain
\[
\begin{aligned}
	F_{p_2}
	&=1+zC(z)\frac{1-z}{1-zt}F_{p_2}=1+zF_eF_{p_2},
\end{aligned}
\]
where the second equality follows
from~\eqref{eq:gf-e-explicit}.
Comparing this with~\eqref{eq:gf-p1}, we conclude that
\[
F_{p_1}=F_{p_2}=\frac{1}{1-zF_e}.
\]
Hence, $p_1\sim_d p_2$ on $\A$.

\smallskip
\noindent\textup{(ii)} For $q_1$, the maximum excludes occurrences within
either block. An occurrence starts at a left-to-right maximum of $A$
or at $n$, as required by cell $(0,2)$, and ends at a right-to-left
minimum of $B$ by cell $(2,0)$. For $q_2$, the maximum excludes
occurrences within $A$ and those joining the blocks. Each occurrence
lies in $B$ or pairs $n$ with a right-to-left minimum of $B$. Therefore $q_1(\pi)=\bigl(\lmax(\alpha)+1\bigr)\rmin(\beta)$ and 
\begin{align}
 q_2(\pi)&=q_2(\beta)+\rmin(\beta).\label{eq:bridge-G}
\end{align}
For a nonempty permutation $\pi=A\,n\,B$, we have
$\rmax(\pi)=1+\rmax(\beta)$.
If $B\neq\varepsilon$, then every right-to-left
minimum of $\pi$ lies in $B$, so
$\rmin(\pi)=\rmin(\beta)$.
We claim that
\[
q_2(\pi)=(\rmax(\pi)-1)\rmin(\pi).
\]
When $B=\varepsilon$, both sides vanish.
Otherwise, by~\eqref{eq:bridge-G} and induction
on $|\pi|$, we obtain
\[
\begin{aligned}
	q_2(\pi)
	&=q_2(\beta)+\rmin(\beta)=(\rmax(\beta)-1)\rmin(\beta)+\rmin(\beta)\\
	&=\rmax(\beta)\rmin(\beta)=(\rmax(\pi)-1)\rmin(\pi).
\end{aligned}
\]
Thus, for every nonempty $\pi=A\,n\,B$, $q_2(\pi)=\rmax(\beta)\rmin(\beta)$.

For $m\geq 0$, define
\[
B_m(z)=\sum_{\substack{\gamma\in\A\\
		\rmin(\gamma)=m}}z^{|\gamma|}
\]
and
\[
\mathcal R_m(z,u)=
\sum_{\substack{\gamma\in\A\\
		\rmin(\gamma)=m}}
z^{|\gamma|}u^{\rmax(\gamma)}.
\]
Clearly, $B_0(z)=\mathcal R_0(z,u)=1$.
Recall that $\rmax(\gamma)=1+\rmax(\beta)$
for every nonempty permutation $\gamma=A\,n\,B$.
Moreover, if $B\neq\varepsilon$, then
$\rmin(\gamma)=\rmin(\beta)$, whereas
$\rmin(\gamma)=1+\rmin(\alpha)$ when
$B=\varepsilon$.
Thus, for $m\geq1$,
\[
\mathcal R_m(z,u)
=zuB_{m-1}(z)+zuC(z)\mathcal R_m(z,u),
\]
which gives
\begin{equation}\label{eq:gf-Rm}
	\mathcal R_m(z,u)
	=\frac{zuB_{m-1}(z)}{1-zuC(z)}.
\end{equation}
Setting $u=1$ and using
$(1-zC(z))^{-1}=C(z)$, we obtain $B_m(z)=zC(z)B_{m-1}(z)$. Since $B_0(z)=1$, it follows by induction that
\begin{equation}\label{eq:gf-Bm}
	B_m(z)=(zC(z))^m.
\end{equation}
Similarly, define
\[
L(z,u):=\sum_{\gamma\in\A}
z^{|\gamma|}u^{\lmax(\gamma)+1}.
\]
Since $\lmax(\gamma)=1+\lmax(\alpha)$
for every nonempty $\gamma=A\,n\,B$, we have
\[
L(z,u)=u+zuC(z)L(z,u).
\]
Hence,
\begin{equation}\label{eq:gf-L}
	L(z,u)=\frac{u}{1-zuC(z)}.
\end{equation}
Combining~\eqref{eq:gf-Rm}, \eqref{eq:gf-Bm},
and~\eqref{eq:gf-L}, we obtain
\begin{equation}\label{eq:gf-BLR}
	B_m(z)L(z,u)=C(z)\mathcal R_m(z,u)
\end{equation}
for $m\geq1$.
When $m=0$, this identity also
holds at $u=1$, since $B_0(z)=\mathcal R_0(z,1)=1$
and $L(z,1)=C(z)$.

Recall that $q_1(\pi)=(\lmax(\alpha)+1)\rmin(\beta)$ and $q_2(\pi)=\rmax(\beta)\rmin(\beta)$ for every nonempty $\pi=A\,n\,B$.
For $q_1$, fixing $\rmin(\beta)=m$ and
summing over all possible $\alpha$ and $\beta$,
we obtain
\[
\sum_{\pi\in\A}z^{|\pi|}t^{q_1(\pi)}
=1+z\sum_{m\geq0}B_m(z)L(z,t^m).
\]
Similarly, since $q_2(\pi)$ depends only on
$\beta$, we have
\[
\sum_{\pi\in\A}z^{|\pi|}t^{q_2(\pi)}
=1+zC(z)\sum_{m\geq0}
\mathcal R_m(z,t^m).
\]
By~\eqref{eq:gf-BLR}, for $m\geq1$, $B_m(z)L(z,t^m)
=C(z)\mathcal R_m(z,t^m)$. This equality also holds for $m=0$, since
$B_0(z)=\mathcal R_0(z,1)=1$ and
$L(z,1)=C(z)$.
Consequently,
\[
\sum_{\pi\in\A}z^{|\pi|}t^{q_1(\pi)}
=
\sum_{\pi\in\A}z^{|\pi|}t^{q_2(\pi)}.
\]
Hence, $q_1\sim_d q_2$ on $\A$.
\end{proof}

We next consider four additional pairs of patterns, using
bivariate generating functions to establish their equidistributions.

Let $\mathcal I\subseteq\A$ denote the set of increasing
permutations, including the empty permutation.
A nonempty permutation in $\A$ begins with $1$ if and only if
it is increasing, since any descent following the initial $1$
would create an occurrence of $132$. The following lemma allows us to establish further
equidistribution results from known ones.

\begin{lemma}\label{lem:recursive-equidistribution}
Let $X,Y:\A\to\mathbb Z_{\ge0}$ be equidistributed on $\A_n$ for every
$n$, with $X(\varepsilon)=Y(\varepsilon)=0$, and write
\[
 H(z,q)=\sum_{\gamma\in\A}z^{|\gamma|}q^{X(\gamma)}
       =\sum_{\gamma\in\A}z^{|\gamma|}q^{Y(\gamma)}.
\]
Define $U(\varepsilon)=V(\varepsilon)=0$ and, for every
nonempty $\pi=A\,n\,B$, set
\[
\begin{aligned}
	U(\pi)&=\boldsymbol1_{b=0}U(\alpha)
	+\boldsymbol1_{a=0}X(\beta),\\
	V(\pi)&=\boldsymbol1_{\alpha\in\mathcal I}Y(\beta).
\end{aligned}
\]
Then $U$ and $V$ are equidistributed on $\A_n$
for every $n$, with common generating function
\begin{equation}\label{eq:recursive-equidistribution}
	\sum_{\pi\in\A}z^{|\pi|}q^{U(\pi)}
	=\sum_{\pi\in\A}z^{|\pi|}q^{V(\pi)}
	=C(z)+\frac{z}{1-z}\bigl(H(z,q)-C(z)\bigr).
\end{equation}
\end{lemma}
\begin{proof}

Since there is exactly one increasing permutation of each length,
including the empty permutation, its generating function is
\[
I(z):=\sum_{\pi\in\mathcal I}z^{|\pi|}
=\frac{1}{1-z}.
\]
Let
\[
F_U(z,q)=\sum_{\pi\in\A}z^{|\pi|}q^{U(\pi)},
\qquad
F_V(z,q)=\sum_{\pi\in\A}z^{|\pi|}q^{V(\pi)}.
\]
For brevity, write $I=I(z)$, $H=H(z,q)$,
$F_U=F_U(z,q)$, and $F_V=F_V(z,q)$.

For $U$, we distinguish three cases.
If $b=0$, then $U(\pi)=U(\alpha)$,
contributing $zF_U$.
If $a=0$ and $b>0$, then $U(\pi)=X(\beta)$,
contributing $z(H-1)$.
If $a,b>0$, then $U(\pi)=0$,
contributing $z(C(z)-1)^2$.
Thus,
\[
F_U=1+zF_U+z(H-1)+z(C(z)-1)^2.
\]
Using $C(z)=1+zC(z)^2$, we obtain
\[
F_U-C(z)=z(F_U-C(z))+z(H-C(z)),
\]
and hence
\[
F_U=C(z)+\frac{z}{1-z}(H-C(z)).
\]

For $V$, if $\alpha\in\mathcal I$,
then $V(\pi)=Y(\beta)$, contributing $zIH$.
Otherwise, $V(\pi)=0$, contributing
$z(C(z)-I)C(z)$.
Therefore,
\begin{small}
\[
\begin{aligned}
	F_V
	&=1+zIH+z(C(z)-I)C(z)=C(z)+zI(H-C(z))=C(z)+\frac{z}{1-z}(H-C(z)).
\end{aligned}
\]
\end{small}
Consequently, $F_U=F_V$, which proves the lemma.
\end{proof}

In addition to the separator statistic $e$, we define
$s(\gamma)$ to be the number of entries of $\gamma$
that are both left-to-right minima and right-to-left
maxima, with $s(\varepsilon)=0$.
We consider the following generating functions:
\begin{align}
	E(z,q)
	&=\sum_{\gamma\in\A}z^{|\gamma|}q^{e(\gamma)}
	=\frac{1+zC(z)(C(z)-1)}{1-zq},
	\label{eq:separator-E}\\
	S(z,q)
	&=\sum_{\gamma\in\A}z^{|\gamma|}q^{s(\gamma)}
	=\frac{1}{1-z(C(z)-1+q)},
	\label{eq:separator-S}\\
	H(z,q)
	&=\sum_{\gamma\in\A}z^{|\gamma|}q^{\rmin(\gamma)}
	=\sum_{\gamma\in\A}z^{|\gamma|}q^{\lmax(\gamma)}
	=\frac{1}{1-zqC(z)}.
	\label{eq:record-H}
\end{align}

Equation~\eqref{eq:separator-E} follows
from~\eqref{eq:separator-recurrence}.
To derive~\eqref{eq:separator-S}, note that
for every nonempty $\pi=A\,n\,B$, $s(\pi)=s(\beta)+\boldsymbol1_{a=0}$. Thus, writing $S=S(z,q)$ for brevity, we have
\[
S=1+zqS+z(C(z)-1)S,
\]
which gives~\eqref{eq:separator-S}.
Finally, the recurrence
$\lmax(\pi)=1+\lmax(\alpha)$ yields
\[
H=1+zqC(z)H,
\]
where $H=H(z,q)$.
Similarly, the recurrence for $\rmin$ gives
\[
H=1+zqH+zC(z)(H-1).
\]
Both equations yield~\eqref{eq:record-H}.

\begin{theorem}\label{thm:separator-equidistributions}
The following pairs of mesh patterns are equidistributed on $\A_n$ for
every $n\ge0$:
\[
\underbrace{\pattern{scale=0.48}{2}{1/1,2/2}{0/0,0/2,1/1,2/0,2/2}}_{p_1}
\sim_d
\underbrace{\pattern{scale=0.48}{2}{1/2,2/1}{0/1,0/2,1/0,1/2,2/1,2/2}}_{q_1},
\qquad
\underbrace{\pattern{scale=0.48}{2}{1/2,2/1}{0/1,0/2,1/2,2/0}}_{p_2}
\sim_d
\underbrace{\pattern{scale=0.48}{2}{1/2,2/1}{0/1,0/2,1/1,2/2}}_{q_2},
\qquad
\underbrace{\pattern{scale=0.48}{2}{1/2,2/1}{0/1,0/2,1/1,1/2,2/0}}_{p_3}
\sim_d
\underbrace{\pattern{scale=0.48}{2}{1/2,2/1}{0/1,0/2,1/1,2/0,2/2}}_{q_3},
\qquad
\underbrace{\pattern{scale=0.48}{2}{1/2,2/1}{0/2,1/0,1/1,2/2}}_{p_4}
\sim_d
\underbrace{\pattern{scale=0.48}{2}{1/2,2/1}{1/1,1/2,2/0,2/2}}_{q_4}.
\]
Writing $F_i(z,q)=\sum_{\pi\in\A}z^{|\pi|}q^{p_i(\pi)}$,
their common generating functions are
\begin{align}
 F_1&=C(z)+z(S-C(z)),&
 F_2&=C(z)+\frac{z}{1-z}(H-C(z)),\label{eq:separator-F12}\\
 F_3&=C(z)+\frac{z}{1-z}(E-C(z)),&
 F_4&=1+zC(z)+zqE(C(z)-1),\label{eq:separator-F34}
\end{align}
where $E,S,H$ are given by
\eqref{eq:separator-E}--\eqref{eq:record-H}.
\end{theorem}
\begin{proof}
The mesh conditions give the following recurrences for nonempty
$\pi=A\,n\,B$.
\begin{align}
 p_1(\pi)&=\boldsymbol1_{b=0}s(\alpha),&
 q_1(\pi)&=\boldsymbol1_{a=0}s(\beta),\label{eq:sep-pair1}\\
 p_2(\pi)&=\boldsymbol1_{b=0}p_2(\alpha)
             +\boldsymbol1_{a=0}\rmin(\beta),&
 q_2(\pi)&=\boldsymbol1_{\alpha\in\mathcal I}\lmax(\beta),\label{eq:sep-pair2}\\
 p_3(\pi)&=\boldsymbol1_{b=0}p_3(\alpha)
             +\boldsymbol1_{a=0}e(\beta),&
 q_3(\pi)&=\boldsymbol1_{\alpha\in\mathcal I}e(\beta),\label{eq:sep-pair3}\\
 p_4(\pi)&=\boldsymbol1_{b>0}(e(\alpha)+1),&
 q_4(\pi)&=q_4(\beta)+e(\beta).\label{eq:sep-pair4}
\end{align}

For~\eqref{eq:sep-pair1}, only pairs containing $n$ contribute.
For $p_1$, this requires $B=\varepsilon$, with the other
entry both a left-to-right minimum and a right-to-left
maximum of $A$. For $q_1$, the analogous condition holds
in $B$, with $A=\varepsilon$.

The pairs $(p_2,q_2)$ and $(p_3,q_3)$ have similar
occurrence structures. For $p_2$ and $p_3$, internal
occurrences arise only in $A$ when $B=\varepsilon$,
while pairs containing $n$ require $A=\varepsilon$.
The other entry must be a right-to-left minimum of $B$
for $p_2$, and a separator of $B$ for $p_3$.
For $q_2$ and $q_3$, no internal occurrences are possible.
A contributing pair starts at $n$ if $A=\varepsilon$;
otherwise, it starts at the first and smallest entry
of $A$, requiring $\alpha\in\mathcal I$.
Its second entry must be a left-to-right maximum of $B$
for $q_2$, and a separator of $B$ for $q_3$.

For $p_4$, no internal pairs contribute, and every occurrence
ends at the first entry of $B$, with its first entry
being either $n$ or a separator of $A$.
For $q_4$, only internal occurrences in $B$ and
pairs consisting of $n$ and a separator of $B$
contribute. This establishes all four recurrences.

For the first pair, exchanging the nonempty block
on either side of $n$ preserves both its length and
the statistic $s$. Thus, $p_1$ and $q_1$ are
equidistributed, with common generating function $C(z)+z(S(z,q)-C(z))$. Applying Lemma~\ref{lem:recursive-equidistribution}
with $(X,Y)=(\rmin,\lmax)$ and $(X,Y)=(e,e)$
establishes the second and third equidistributions,
respectively, together with their generating functions.
For the fourth pair, define
\[
K(z,q)=\sum_{\gamma\in\A}
z^{|\gamma|}q^{q_4(\gamma)+e(\gamma)}.
\]
For brevity, write $K=K(z,q)$ and $E=E(z,q)$.
Combining~\eqref{eq:sep-pair4} with
\eqref{eq:separator-recurrence}, we obtain
\[
q_4(\pi)+e(\pi)=
\begin{cases}
	e(\alpha)+1, & b=0,\\
	q_4(\beta)+e(\beta), & b>0.
\end{cases}
\]
Hence, $K=1+zqE+zC(z)(K-1)$. Using $(1-zC(z))^{-1}=C(z)$, we obtain $K-1=zqEC(z)$. It follows from~\eqref{eq:sep-pair4} that
\[
\begin{aligned}
	\sum_{\pi\in\A}z^{|\pi|}q^{q_4(\pi)}
	&=1+zC(z)K=1+zC(z)+z^2qEC(z)^2=1+zC(z)+zqE(C(z)-1),
\end{aligned}
\]
where the last equality follows from
$C(z)=1+zC(z)^2$.
On the other hand, separating the cases
$B=\varepsilon$ and $B\neq\varepsilon$ gives
\[
\sum_{\pi\in\A}z^{|\pi|}q^{p_4(\pi)}
=1+zC(z)+zqE(C(z)-1).
\]
Thus, $p_4\sim_d q_4$ on $\A$.
\end{proof}

\subsection{A uniform recurrence for occurrence counts}
\label{sec:uniform-recurrence}

We now derive a recurrence that applies to every mesh pattern of
length~$2$. The four possible positions of an occurrence relative to
$\pi=A\,n\,B$ give its contribution in terms of $\alpha$ and $\beta$.
The following two subsections use this recurrence to establish the
remaining equidistributions needed for the classification.

For $p=(\tau,R)$, put $r_{ij}=\boldsymbol1_{(i,j)\in R}$ and $\delta=1-r_{20}\boldsymbol1_{b>0}$. Define three mesh patterns of length~$1$ by the shading sets
\[
\begin{aligned}
 R_0&=R\cap\{0,1\}^2,\\
 R_1&=\{(i,j-1):(i,j)\in R\cap(\{0,1\}\times\{1,2\})\},\\
 R_2&=\{(i-1,j):(i,j)\in R\cap(\{1,2\}\times\{0,1\})\}.
\end{aligned}
\]
For $i=0,1,2$, let $u_i(\gamma)$ count occurrences of $(1,R_i)$ in
$\gamma$.

\begin{lemma}\label{lem:uniform-root}
For every mesh pattern $p=(\tau,R)$ of length~$2$ and every nonempty
$\pi=A\,n\,B\in\A$,
\begin{align}
 p(\pi)={}&\delta(1-r_{22})p(\alpha)+(1-r_{02})p(\beta)
 \notag\\
 &+\begin{cases}
 \delta u_0(\alpha),&\tau=12,\\
 \bigl(1-r_{01}\boldsymbol1_{a>0}
       +(1-r_{12})u_1(\alpha)\bigr)u_2(\beta),&\tau=21.
 \end{cases}\label{eq:uniform-root}
\end{align}
For a mesh pattern $u$ of length~$1$, write
$\eta_{ij}=\boldsymbol1_{(i,j)\in R_u}$. Its occurrence count satisfies
\begin{align}
 u(\pi)={}&(1-\eta_{11})(1-\eta_{10}\boldsymbol1_{b>0})u(\alpha)
          +(1-\eta_{01})u(\beta)\notag\\
 &+(1-\eta_{00}\boldsymbol1_{a>0})
   (1-\eta_{10}\boldsymbol1_{b>0}).\label{eq:uniform-single}
\end{align}
All these counts are zero on the empty permutation.
\end{lemma}

\begin{proof}
An occurrence entirely contained in $A$ has $n$ in cell $(2,2)$.
If $B\ne\varepsilon$, every entry of $B$ lies in cell $(2,0)$.
Thus these occurrences contribute $\delta(1-r_{22})p(\alpha)$.
For a pair entirely contained in $B$, all entries outside $B$ lie in
cell $(0,2)$, so its contribution is $(1-r_{02})p(\beta)$.

An increasing pair meeting $n$ is of the form $(x,n)$ with $x\in A$.
The restrictions on $x$ within $A$ are exactly those defining $u_0$.
The entries of $B$ lie below $x$ and to the right of $n$, giving the
factor $\delta$. No increasing pair joins $A$ to $B$.

For a decreasing pair $(n,y)$ with $y\in B$, the entries of $A$ lie
in cell $(0,1)$. Hence its contribution is
$(1-r_{01}\boldsymbol1_{a>0})u_2(\beta)$.
For a decreasing pair $(x,y)$ with $x\in A$ and $y\in B$, the maximum
$n$ lies in cell $(1,2)$. If that cell is unshaded, the conditions on
$x$ and $y$ are precisely those defining $u_1$ and $u_2$, respectively.
Their contribution is therefore $(1-r_{12})u_1(\alpha)u_2(\beta)$.
These cases exhaust all pairs and prove~\eqref{eq:uniform-root}.

For~\eqref{eq:uniform-single}, a selected entry in $A$ has $n$ above
and to its right, and all entries of $B$ below and to its right.
A selected entry in $B$ has all entries outside $B$ above and to its
left. Finally, if the selected entry is $n$, the entries of $A$ and $B$
lie below it, on its left and right, respectively. These three cases
give the three terms in~\eqref{eq:uniform-single}.
\end{proof}

For any mesh pattern $p$, define
\[
P_{p,n}(t)=\sum_{\pi\in\A_n}t^{p(\pi)},
\qquad
F_p(z,t)=\sum_{n\geq0}P_{p,n}(t)z^n.
\]
The same notation applies to other permutation statistics.
To label the length-$2$ mesh patterns in the tables below,
we encode each shading set $R\subseteq\{0,1,2\}^2$ by
\[
m(R)=\sum_{(i,j)\in R}2^{3i+j}.
\]
This assigns a unique integer between $0$ and $511$
to each shading set. We write $[\tau;m(R)]$
for $(\tau,R)$ and abbreviate $[12;m]$ and $[21;m]$
as $a_m$ and $d_m$, respectively.
\newcommand{\mpa}[1]{a_{#1}}
\newcommand{\mpd}[1]{d_{#1}}

\subsection{Further equidistributions under involutions}
\label{sec:recursive-involutions}

We use the occurrence recurrence to construct bijections
for further pairs of patterns. These bijections are defined
using the decomposition $\pi=A\,n\,B$.
We first introduce the auxiliary statistics needed in the proofs.

Let $\nu$, $\iota$, and $j$ be the indicator functions
for nonempty permutations, nonempty increasing permutations,
and permutations of length $1$, respectively.
For a nonempty permutation $\gamma$, let $f(\gamma)$,
$h(\gamma)$, and $g(\gamma)$ indicate whether
$\gamma$ begins with its maximum, ends with its maximum,
and ends with its minimum, respectively.
All six statistics vanish on $\varepsilon$.
For $\pi=A\,n\,B$, write $\epsilon_A=\boldsymbol1_{a=0}$ and $\epsilon_B=\boldsymbol1_{b=0}$.
In particular, $f(\pi)=\epsilon_A$, $h(\pi)=\epsilon_B$, and
$j(\pi)=\epsilon_A\epsilon_B$.

For every $\pi\in\A$, we have the following pointwise identities:
\begin{align}
 d_{14}(\pi)=d_{176}(\pi)&=\lmin(\pi)-\nu(\pi),\notag\\
 d_{30}(\pi)=d_{228}(\pi)&=\nu(\pi)-\iota(\pi),\label{eq:auxiliary-d}\\
 a_{94}(\pi)+h(\pi)&=e(\pi),\notag\\
 a_{95}(\pi)+j(\pi)&=\iota(\pi),\label{eq:auxiliary-e}\\
 a_7(\pi)+\nu(\pi)&=\lmax(\pi),\notag\\
 a_{30}(\mu(\pi))+h(\mu(\pi))&=s(\pi),\label{eq:auxiliary-records}\\
 a_{31}(\mu(\pi))+j(\mu(\pi))&=g(\pi).
 \label{eq:auxiliary-end}
\end{align}
\begin{samepage}
To verify these identities, substitute the relevant shading sets
in~\eqref{eq:uniform-root}. For every nonempty $\pi$, this gives
\[
\begin{aligned}
 d_{14}(\pi)&=d_{14}(\alpha)+\lmin(\beta),&
 d_{228}(\pi)&=\epsilon_Bd_{228}(\alpha)+\nu(\beta),\\
 d_{176}(\pi)&=d_{176}(\alpha)+d_{176}(\beta)+\nu(\beta),&
 a_{94}(\pi)&=\epsilon_B(a_{94}(\alpha)+h(\alpha)),\\
 d_{30}(\pi)&=d_{30}(\alpha)+(\epsilon_A+\iota(\alpha))\nu(\beta),&
 a_{95}(\pi)&=\epsilon_B(a_{95}(\alpha)+j(\alpha)),\\
 a_7(\pi)&=a_7(\alpha)+\nu(\alpha),&
 a_{30}(\pi)&=a_{30}(\alpha)+h(\alpha),\\
 a_{31}(\pi)&=a_{31}(\alpha)+j(\alpha).
\end{aligned}
\]
\end{samepage}
Since $\lmin(\pi)=\lmin(\alpha)+\lmin(\beta)+\epsilon_A$ and $\iota(\pi)=\epsilon_B(\iota(\alpha)+\epsilon_A)$, the first four recurrences prove~\eqref{eq:auxiliary-d} by induction.
For example, both expressions for $d_{30}(\pi)$ and $d_{228}(\pi)$
reduce, under the induction hypothesis, to
$1-\epsilon_B(\epsilon_A+\iota(\alpha))$.
Adding $h(\pi)$ and $j(\pi)$ to the next two recurrences gives the
recurrences for $e$ and $\iota$, proving~\eqref{eq:auxiliary-e}.
The recurrence for $a_7(\pi)+\nu(\pi)$ is that for $\lmax(\pi)$.
Finally, put $T(\gamma)=a_{30}(\gamma)+h(\gamma)$ and
$W(\gamma)=a_{31}(\gamma)+j(\gamma)$ for $\gamma\in\A$. Then $T(\pi)=T(\alpha)+\epsilon_B$ and $W(\pi)=W(\alpha)+j(\pi)$. Applying these equations to $\mu(\pi)$ and using $s(\pi)=s(\beta)+\epsilon_A$ and $g(\pi)=g(\beta)+j(\pi)$ proves the last two identities by induction. The initial values in all
cases agree on $\varepsilon$.

We next define the five involutions used in Table~\ref{tab:tree-identities}.
All maps fix $\varepsilon$ and the permutation $1$.
Let $\phi_0$ be the identity and let $\phi_2=\mu$.
For $n\ge2$, define
\[
 \phi_1(\pi)=
 \begin{cases}
   (\phi_1(\alpha)+b)\,n\,\phi_1(\beta),&a,b>0,\\
   n\,\phi_1(\alpha),&a>0=b,\\
   \phi_1(\beta)\,n,&b>0=a.
 \end{cases}
\]
Thus the order of the two blocks changes at a recursive step precisely
when exactly one block is nonempty.
The remaining maps are
\[
\begin{aligned}
 \phi_3(\pi)&=(\mu(\alpha)+b)\,n\,\mu(\beta),\\
 \phi_4(\pi)&=(\beta+a)\,n\,\alpha.
\end{aligned}
\]
These maps preserve $\A_n$. For $\phi_1$, induction on $n$ shows that
applying the map twice restores both blocks and their order, since
the number of nonempty blocks is preserved at each recursive step.
Applying $\phi_3$ twice applies $\mu$ twice to each block, whereas
applying $\phi_4$ twice exchanges the blocks twice.
Since $\mu$ is an involution, all five maps are involutions on each $\A_n$.

\begin{theorem}[Equidistributions under involutions]
\label{thm:additional-involutions}
The two mesh patterns in each pair of Table~\ref{tab:tree-identities}
are equidistributed on $\A$. More precisely, if $(p,p')$ is listed
with $\phi_i$, where $0\le i\le4$, then $p(\pi)=p'(\phi_i(\pi))$ for $\pi\in\A$.
\end{theorem}

\begingroup
\small
\setlength{\tabcolsep}{2pt}

\begin{longtable}{@{}ccccccc@{}}
\caption{Pairs $(p,p')$ with $p(\pi)=p'(\phi(\pi))$
for all $\pi\in\A$.}
\label{tab:tree-identities}\\
\toprule
\shortstack{Bijection $\phi$} &
\multicolumn{6}{c@{}}{\makebox[0pt]{Pairs of patterns $(p,p')$}}\\
\midrule
\endfirsthead
\toprule
\shortstack{Bijection\\$\phi$} &
\multicolumn{6}{c@{}}{\makebox[0pt]{Pairs of patterns $(p,p')$}}\\
\midrule
\endhead

$\phi_0$
 & $(\mpa{86},\mpa{71})$
 & $(\mpa{334},\mpa{94})$
 & $(\mpa{335},\mpa{95})$
 & $(\mpd{176},\mpd{14})$
 & $(\mpd{228},\mpd{30})$
 & $(\mpd{178},\mpd{58})$ \\
 & $(\mpd{182},\mpd{62})$
 & $(\mpd{224},\mpd{104})$
 & $(\mpd{226},\mpd{106})$
 & $(\mpd{230},\mpd{110})$
 & $(\mpd{292},\mpd{262})$
 & $(\mpd{300},\mpd{270})$ \\
 & $(\mpd{312},\mpd{282})$
 & $(\mpd{406},\mpd{286})$
 & $(\mpd{362},\mpd{314})$
 & $(\mpd{434},\mpd{314})$
 & $(\mpd{482},\mpd{314})$
 & $(\mpd{334},\mpd{316})$ \\
 & $(\mpd{366},\mpd{318})$
 & $(\mpd{438},\mpd{318})$
 & $(\mpd{486},\mpd{318})$
 & $(\mpd{356},\mpd{326})$
 & & \\
\addlinespace

$\phi_1$
 & $(\mpd{106},\mpa{67})$
 & $(\mpd{242},\mpa{83})$
 & $(\mpd{250},\mpa{91})$
 & $(\mpd{502},\mpa{343})$
 & $(\mpd{446},\mpa{350})$
 & $(\mpd{510},\mpa{351})$ \\
\addlinespace

$\phi_2$
 & $(\mpd{282},\mpa{7})$
 & $(\mpd{398},\mpa{30})$
 & $(\mpd{134},\mpa{258})$
 & $(\mpd{52},\mpa{272})$
 & $(\mpd{308},\mpa{276})$
 & $(\mpd{188},\mpa{282})$ \\
 & $(\mpd{508},\mpa{287})$
 & $(\mpd{166},\mpa{322})$
 & $(\mpd{422},\mpa{326})$
 & $(\mpd{54},\mpa{336})$
 & $(\mpd{310},\mpa{340})$
 & \\
\addlinespace

$\phi_3$
 & $(\mpa{350},\mpa{343})$
 & $(\mpa{276},\mpa{7})$
 & $(\mpa{277},\mpa{30})$
 & $(\mpa{285},\mpa{31})$
 & $(\mpa{340},\mpa{326})$
 & \\
\addlinespace

$\phi_4$
 & $(\mpd{374},\mpa{94})$
 & $(\mpd{382},\mpa{95})$
 & $(\mpd{358},\mpa{332})$
 & $(\mpd{494},\mpa{349})$
 & $(\mpd{270},\mpa{261})$
 & $(\mpd{326},\mpa{268})$ \\
 & $(\mpd{372},\mpa{270})$
 & $(\mpd{380},\mpa{271})$
 & & & & \\

\bottomrule
\end{longtable}
\endgroup

\begin{proof}
\begin{samepage}
We verify the identities separately for the five maps.
All pattern counts vanish on permutations of length at most~$1$.

\smallskip
\noindent\textup{(i)} For $\phi_0$, the following groups of patterns have
the displayed recurrence. In each row, $P$ denotes any pattern in
that row.
\[
\begin{array}{l|l||l|l}
 \text{Patterns }P & P(\pi) &
 \text{Patterns }P & P(\pi)\\ \hline
 a_{86},a_{71} & \epsilon_B(P(\alpha)+\nu(\alpha)) &
 d_{312},d_{282} & P(\beta)+\nu(\beta)\\
 d_{178},d_{58} & P(\alpha)+P(\beta)+\epsilon_A\nu(\beta) &
 d_{406},d_{286} & (\epsilon_A+\iota(\alpha))\nu(\beta)\\
 d_{182},d_{62} & P(\alpha)+\epsilon_A\nu(\beta) &
 d_{362},d_{434} & P(\beta)+\epsilon_A\nu(\beta)\\
 d_{224},d_{104} & \epsilon_BP(\alpha)+P(\beta)+\nu(\beta) &
 d_{482},d_{314} & P(\beta)+\epsilon_A\nu(\beta)\\
 d_{226},d_{106} & \epsilon_BP(\alpha)+P(\beta)+\epsilon_A\nu(\beta) &
 d_{334},d_{316} & \nu(\beta)\\
 d_{230},d_{110} & \epsilon_BP(\alpha)+\epsilon_A\nu(\beta) &
 d_{366},d_{438} & \epsilon_A\nu(\beta)\\
 d_{292},d_{262} & b &
 d_{486},d_{318} & \epsilon_A\nu(\beta)\\
 d_{300},d_{270} & \lmin(\beta) &
 d_{356},d_{326} & \rmin(\beta)
\end{array}
\]
\end{samepage}
These recurrences follow from~\eqref{eq:uniform-root}, using
$\epsilon_A+\nu(\alpha)=1$ where necessary. Equal initial values and
induction give equality within each row.
For the two remaining pairs of increasing patterns,
\[
\begin{aligned}
 a_{334}(\pi)&=\epsilon_Be(\alpha)
             =\epsilon_B(a_{94}(\alpha)+h(\alpha))
             =a_{94}(\pi),\\
 a_{335}(\pi)&=\epsilon_B\iota(\alpha)
             =\epsilon_B(a_{95}(\alpha)+j(\alpha))
             =a_{95}(\pi).
\end{aligned}
\]
The pairs $(d_{176},d_{14})$ and $(d_{228},d_{30})$ follow
from~\eqref{eq:auxiliary-d}. This covers every pair listed with $\phi_0$.

\smallskip
\noindent\textup{(ii)} For $\phi_1$, consider first the three choices $(p,p',\xi,\zeta)\in \{
 (d_{106},a_{67},\nu,\nu),\
 (d_{242},a_{83},h,f)$, 
 $(d_{250},a_{91},j,j)\}$. Their recurrences are
\[
\begin{aligned}
 p(\pi)&=\epsilon_Bp(\alpha)+p(\beta)+\epsilon_A\xi(\beta),\\
 p'(\pi)&=\epsilon_Bp'(\alpha)+p'(\beta)+\epsilon_B\zeta(\alpha).
\end{aligned}
\]
In all three cases, $\xi(\gamma)=\zeta(\phi_1(\gamma))$.
If $a,b>0$, both sides of the desired identity reduce to the
corresponding count on $\beta$.
If $a>0=b$, the image has an empty left block, and the two counts
reduce to $p(\alpha)$ and $p'(\phi_1(\alpha))$.
If $b>0=a$, the image has an empty right block, and they reduce to $p(\beta)+\xi(\beta)$ and $p'(\phi_1(\beta))+\zeta(\phi_1(\beta))$. Induction proves all three identities.
For the remaining three pairs, the choices are
\[
 (p,p',\xi,\zeta)\in\{
 (d_{502},a_{343},h,f),\
 (d_{446},a_{350},f,h),\
 (d_{510},a_{351},j,j)\},
\]
and the recurrences are simply
$p(\pi)=\epsilon_A\xi(\beta)$ and
$p'(\pi)=\epsilon_B\zeta(\alpha)$.
The definition of $\phi_1$ and the same identities for the indicators
give the assertion directly.

\smallskip
\noindent\textup{(iii)} For $\phi_2=\mu$, six pairs have the following
recurrences:
\[
\begin{array}{c|l|l}
 (p,p')&p(\pi)&p'(\pi)\\ \hline
 (d_{282},a_7)&p(\beta)+\nu(\beta)&p'(\alpha)+\nu(\alpha)\\
 (d_{134},a_{258})&p(\alpha)+\rmax(\beta)&p'(\beta)+\lmax(\alpha)\\
 (d_{52},a_{272})&p(\alpha)+\lmax(\beta)&p'(\beta)+\rmax(\alpha)\\
 (d_{188},a_{282})&p(\alpha)+f(\beta)&p'(\beta)+h(\alpha)\\
 (d_{166},a_{322})&p(\alpha)+\epsilon_A\rmax(\beta)&
                  p'(\beta)+\epsilon_B\lmax(\alpha)\\
 (d_{54},a_{336})&p(\alpha)+\epsilon_A\lmax(\beta)&
                  p'(\beta)+\epsilon_B\rmax(\alpha)
\end{array}
\]
The decomposition of $\mu(\pi)$ exchanges the roles of $\alpha$ and
$\beta$ and applies $\mu$ to both. Moreover,
$\lmax(\mu(\gamma))=\rmax(\gamma)$,
$\rmax(\mu(\gamma))=\lmax(\gamma)$, and
$f(\mu(\gamma))=h(\gamma)$ for every $\gamma\in\A$.
Thus induction proves each identity in the table.
For four further pairs the formulas are
\[
\begin{array}{c|l|l||c|l|l}
 (p,p') & p(\pi) & p'(\pi) &
 (p,p') & p(\pi) & p'(\pi)\\ \hline
 (d_{308},a_{276}) & \lmax(\beta) & \rmax(\alpha) &
 (d_{422},a_{326}) & \epsilon_A\rmax(\beta) & \epsilon_B\lmax(\alpha)\\
 (d_{508},a_{287}) & j(\beta) & j(\alpha) &
 (d_{310},a_{340}) & \epsilon_A\lmax(\beta) & \epsilon_B\rmax(\alpha)
\end{array}
\]
so the same properties of $\mu$ give the identities directly.
Finally, $d_{398}(\pi)=s(\beta)
 =a_{30}(\mu(\beta))+h(\mu(\beta))
 =a_{30}(\mu(\pi))$,
where the middle equality follows from~\eqref{eq:auxiliary-records}.

\smallskip
\noindent\textup{(iv)} For $\phi_3$, the left and right blocks have
standardizations $\mu(\alpha)$ and $\mu(\beta)$, respectively.
Since $f(\mu(\alpha))=h(\alpha)$, we have $a_{350}(\pi)=\epsilon_Bh(\alpha)
 =\epsilon_Bf(\mu(\alpha))
 =a_{343}(\phi_3(\pi))$.
 
For the other four pairs, equations~\eqref{eq:auxiliary-records}--\eqref{eq:auxiliary-end} give
\[
\begin{aligned}
 a_{276}(\pi)&=\rmax(\alpha)
             =a_7(\mu(\alpha))+\nu(\alpha)
             =a_7(\phi_3(\pi)),\\
 a_{277}(\pi)&=s(\alpha)
             =a_{30}(\mu(\alpha))+h(\mu(\alpha))
             =a_{30}(\phi_3(\pi)),\\
 a_{285}(\pi)&=g(\alpha)
             =a_{31}(\mu(\alpha))+j(\alpha)
             =a_{31}(\phi_3(\pi)),\\
 a_{340}(\pi)&=\epsilon_B\rmax(\alpha)
             =\epsilon_B\lmax(\mu(\alpha))
             =a_{326}(\phi_3(\pi)).
\end{aligned}
\]

\smallskip
\noindent\textup{(v)} For $\phi_4$, the eight pairs have the following
formulas by~\eqref{eq:uniform-root} and~\eqref{eq:auxiliary-e}:
\[
\begin{array}{c|l|l||c|l|l}
 (p,p') & p(\pi) & p'(\pi) &
 (p,p') & p(\pi) & p'(\pi)\\ \hline
 (d_{374},a_{94}) & \epsilon_Ae(\beta) & \epsilon_Be(\alpha) &
 (d_{270},a_{261}) & \lmin(\beta) & \lmin(\alpha)\\
 (d_{382},a_{95}) & \epsilon_A\iota(\beta) & \epsilon_B\iota(\alpha) &
 (d_{326},a_{268}) & \rmin(\beta) & \rmin(\alpha)\\
 (d_{358},a_{332}) & \epsilon_A\rmin(\beta) & \epsilon_B\rmin(\alpha) &
 (d_{372},a_{270}) & e(\beta) & e(\alpha)\\
 (d_{494},a_{349}) & \epsilon_Ag(\beta) & \epsilon_Bg(\alpha) &
 (d_{380},a_{271}) & \iota(\beta) & \iota(\alpha)
\end{array}
\]
The left block of $\phi_4(\pi)$ has standardization $\beta$, and its
right block is empty exactly when $A$ is empty.
Substituting these facts into the third column gives $p'(\phi_4(\pi))=p(\pi)$
in every row. Each $\phi_i$ is a size-preserving bijection on $\A$. Therefore all the
listed pointwise identities imply the stated equidistributions.
\end{proof}

\subsection{Common bivariate generating functions}
\label{sec:additional-series}

Recall from Section~\ref{sec:uniform-recurrence} that
$F_p(z,t)=\sum_{\pi\in\A}z^{|\pi|}t^{p(\pi)}$.
We derive common generating functions for the remaining groups of
patterns. With the involutions in the previous subsection,
these identities complete the equidistribution relations in
Section~\ref{sec:distribution}.

In this subsection, write $E=E(z,t)$, $S=S(z,t)$, and $H=H(z,t)$ for
the series in~\eqref{eq:separator-E}--\eqref{eq:record-H}, with the
occurrence variable denoted by $t$. Define $X=X(z,t)$ and $N=N(z,t)$
by $X=1+z(X-1+t)X$ and $N=1+z[1+t(N-1)]N$, with constant term~$1$. The recurrence
$\lmin(\pi)=\lmin(\alpha)+\lmin(\beta)+\epsilon_A$ shows that $X$
marks $\lmin$. Equation~\eqref{eq:uniform-root} shows that $N$ is
the generating function for $a_3$.

\begin{theorem}\label{thm:common-series}
The mesh patterns in each row of Table~\ref{tab:common-series} are
equidistributed on $\A$ and have the given common generating
function $F_p(z,t)$. Class labels refer to
Table~\ref{tab:all-distribution-classes}.
\end{theorem}

\begingroup
\small
\begin{longtable}{@{}lcc@{}}
\caption{Common bivariate generating functions for the remaining representatives.}
\label{tab:common-series}\\
\toprule Class & Representatives & Common series\\
\midrule
\endfirsthead
\toprule Class & Representatives & Common series\\
\midrule
\endhead
D001 & $\mpa{7},\mpa{21},\mpa{268},\mpa{273}$ & $1+zC(z)H$ \\*[2pt]
D004 & $\mpa{3},\mpa{17}$ & $N$ \\*[2pt]
D005 & $\mpa{15},\mpa{71},\mpa{270},\mpd{370}$ & $1+zC(z)E$ \\*[2pt]
D006 & $\mpa{30},\mpd{174}$ & $1+zC(z)S$ \\*[2pt]
D007 & $\mpa{87},\mpa{271},\mpd{238},\mpd{246},\mpd{378}$ & $C(z)+\dfrac{(t-1)z^2C(z)}{1-z}$ \\*[2pt]
D010 & $\mpa{29},\mpa{275}$ & $\dfrac{1}{1-zC(z)(1+z(t-1))}$ \\*[2pt]
D011 & $\mpa{258},\mpa{272}$ & $\dfrac{1}{1-zH}$ \\*[2pt]
D014 & $\mpd{110},\mpd{122},\mpd{244},\mpd{286}$ & $C(z)+\dfrac{(t-1)z(C(z)-1)}{1-z}$ \\*[2pt]
D016 & $\mpa{261},\mpd{46}$ & $1+zC(z)X$ \\*[2pt]
D017 & $\mpd{22},\mpd{28}$ & $C(z)+\dfrac{zC(z)(H-C(z))}{1-z}$ \\*[2pt]
D020 & $\mpa{95},\mpd{254}$ & $C(z)+\dfrac{(t-1)z^2}{1-z}$ \\*[2pt]
\bottomrule
\end{longtable}
\endgroup

\begin{proof}
We first record three consequences of~\eqref{eq:uniform-root}.
Let $u(\varepsilon)=0$ and let
$U(z,t)=\sum_{\gamma\in\A}z^{|\gamma|}t^{u(\gamma)}$.
For a pattern $p$ with $F=F_p(z,t)$, the following recurrences give
the indicated generating functions:
\[
\begin{array}{l|l}
 p(\pi)&F\\ \hline
 u(\alpha)\ \text{or}\ p(\alpha)+\epsilon_Au(\beta)
     &1+zC(z)U\\[2pt]
 p(\beta)+u(\alpha)&(1-zU)^{-1}\\[2pt]
 \epsilon_Bp(\alpha)+\epsilon_Au(\beta)
     &C(z)+\dfrac{z}{1-z}(U-C(z)).
\end{array}
\]
For the second recurrence in the first row, separating $a=0$ and
$a>0$ gives
$F=1+zU+zC(z)(F-1)$, and hence $F=1+zC(z)U$.
The second row follows from $F=1+zUF$.
The last row follows from the same three cases as in the proof of
Lemma~\ref{lem:recursive-equidistribution}.

For an indicator $u$, write $U=C(z)+(t-1)J_u$, where $J_u$ counts
the permutations $\gamma$ for which $u(\gamma)=1$. Then
\[
 J_\nu=C(z)-1,\qquad J_\iota=\frac{z}{1-z},\qquad
 J_f=J_h=J_g=zC(z),\qquad J_j=z.
\]
For $f$ and $h$, the value~$1$ forces $A=\varepsilon$ and
$B=\varepsilon$, respectively. For $g$, delete the final minimum
and standardize to obtain an arbitrary member of $\A$.

For each group below, the occurrence recurrences follow by substituting
the shading sets in~\eqref{eq:uniform-root}. Every generating function
has constant term~$1$. Since each recursive term carries a factor $z$,
the equations determine their coefficients successively and establish
identities of formal power series.

\smallskip
\noindent\textup{(i)} For class D001, $a_7(\pi)=\lmax(\pi)-\nu(\pi)$, $a_{268}(\pi)=\rmin(\alpha)$, and $a_{273}(\pi)=a_{273}(\beta)+s(\alpha)$. The first identity and $H-1=ztC(z)H$ give
$F_{a_7}=1+(H-1)/t=1+zC(z)H$.
The first two rows of the recurrence table give
$F_{a_{268}}=1+zC(z)H$ and $F_{a_{273}}=(1-zS)^{-1}$.
The formulas for $S$ and $H$ imply
$(1-zS)^{-1}=1+zC(z)H$.
For $p=a_{21}$, the recurrence is
$p(\pi)=p(\alpha)+s(\alpha)$.
Let $K$ mark $p(\pi)+s(\pi)$.
Since $s(\pi)=s(\beta)+\epsilon_A$,
\[
 F=1+zC(z)K,\qquad K=1+zS(K-1+t).
\]
Solving the second equation gives $K=H$, and hence the same series
for $a_{21}$.

\smallskip
\noindent\textup{(ii)} For class D004, take $p=a_{17}$.
Its recurrence is
$p(\pi)=p(\alpha)+p(\beta)+s(\alpha)$.
With $K$ marking $p(\pi)+s(\pi)$, we obtain
\[
 F=1+zKF,\qquad K=1+zK(K-1+t).
\]
These equations give $K-1=t(F-1)$, and consequently
$F=1+z[1+t(F-1)]F$. Thus $F=N$, as for $a_3$.

\smallskip
\noindent\textup{(iii)} For class D005, the formula
$a_{270}(\pi)=e(\alpha)$ gives $F_{a_{270}}=1+zC(z)E$.
For $p=a_{15}$, we have
$p(\pi)=p(\alpha)+\iota(\alpha)$.
On a nonempty increasing permutation of length $n$, its value is
$n-1$. Therefore
\[
 F=1+zC(z)\left(F+\frac{(t-1)z}{1-zt}\right).
\]
For $p=a_{71}$, the recurrence is
$p(\pi)=\epsilon_B(p(\alpha)+\nu(\alpha))$, giving
\[
 F=1+z[1+t(F-1)]+zC(z)(C(z)-1).
\]
Finally, for $p=d_{370}$,
$p(\pi)=p(\beta)+\epsilon_Ae(\beta)$.
If $K$ marks $p(\pi)+e(\pi)$,
separating $b=0$ and $b>0$ gives
\[
 F=1+z(C(z)-1)F+zK,\qquad K=F+z(tE-C(z)).
\]
Solving each of these equations, using $E=\frac{C(z)(1-z)}{1-zt}$ and $C(z)-1=zC(z)^2$, gives $F=1+zC(z)E$.

\smallskip
\noindent\textup{(iv)} For class D006,
$d_{174}(\pi)=d_{174}(\alpha)+\epsilon_As(\beta)$,
so the first row gives $F_{d_{174}}=1+zC(z)S$.
For $p=a_{30}$, the recurrence is
$p(\pi)=p(\alpha)+h(\alpha)$.
Let $K$ mark $p(\pi)+h(\pi)$.
Since $h(\pi)=\epsilon_B$,
\[
 F=1+zC(z)K,\qquad K=F+(t-1)zK.
\]
It follows that $K=S$ and $F=1+zC(z)S$.

\smallskip
\noindent\textup{(v)} For class D007, the count of $a_{271}$ is
$\iota(\alpha)$, so its generating function is
\[
 1+zC(z)(C(z)+(t-1)J_\iota)
 =C(z)+\frac{(t-1)z^2C(z)}{1-z}.
\]
For $d_{238}$ and $d_{246}$, the last row of the recurrence table
applies with $u=g$ and $u=h$, respectively, giving the same series.
For $p=a_{87}$, we have
$p(\pi)=\epsilon_B(p(\alpha)+f(\alpha))$.
This count is zero when $f(\pi)=1$, since then $\alpha=\varepsilon$.
Consequently,
\[
 F-C(z)=z(F-C(z))+(t-1)zJ_f.
\]
For $p=d_{378}$,
$p(\pi)=p(\beta)+\epsilon_A\iota(\beta)$, and $p$ vanishes on
increasing permutations. Thus
\[
 F-C(z)=zC(z)(F-C(z))+(t-1)zJ_\iota.
\]
The values of $J_f,J_\iota$ and $(1-zC(z))^{-1}=C(z)$ give the
displayed series in both cases.

\smallskip
\noindent\textup{(vi)} For class D010,
$a_{275}(\pi)=a_{275}(\beta)+f(\alpha)$.
The second row therefore gives
\[
 F_{a_{275}}=\frac{1}{1-zC(z)(1+z(t-1))}.
\]
For $p=a_{29}$, the recurrence is
$p(\pi)=p(\alpha)+g(\alpha)$.
Let $K$ mark $p(\pi)+g(\pi)$.
Then $F=1+zC(z)K$.
The contribution to $F$ from permutations ending in their minimum is $z+z^2C(z)K=zF$. Indeed, the term $z$ accounts for the permutation $1$; otherwise
$B$ ends in its minimum and contributes $J_g=zC(z)$.
Hence $K=F+(t-1)zF$, which gives the same series.

For class D011, the second row applies to $a_{258}$ and $a_{272}$
with $u=\lmax$ and $u=\rmax$, respectively.
Both record statistics have generating function $H$, since $\mu$
interchanges them. Thus both pattern series are $(1-zH)^{-1}$.

\smallskip
\noindent\textup{(vii)} For class D014, the last row with $u=\nu$
gives
\[
 F_{d_{110}}=C(z)+\frac{(t-1)z(C(z)-1)}{1-z}.
\]
For $p=d_{286}$,
$p(\pi)=(\epsilon_A+\iota(\alpha))\nu(\beta)$.
This count is an indicator, equal to~$1$ exactly when $A$ is increasing and
$B$ is nonempty. Here the empty $A$ is allowed. Thus
$F-C(z)=(t-1)z(C(z)-1)/(1-z)$.

For $p=d_{244}$, the recurrence is
$p(\pi)=\epsilon_Bp(\alpha)+h(\beta)$.
Separating $b=0$ and $b>0$ yields
\[
 F-C(z)=z(F-C(z))+(t-1)zC(z)J_h.
\]
Since $J_h=zC(z)$, this gives the same series.
For $p=d_{122}$, $p(\pi)=\epsilon_Bp(\alpha)+p(\beta)
                    +\epsilon_A\iota(\beta)$. The count vanishes on increasing permutations. Summing over the
three cases $b=0$, $a=0<b$, and $a,b>0$ gives
\[
 (1-z-zC(z))(F-C(z))=(t-1)zJ_\iota.
\]
Using $1-z-zC(z)=C(z)^{-2}$ again gives the displayed series.

\smallskip
\noindent\textup{(viii)} For class D016, $a_{261}(\pi)=\lmin(\alpha)$ and $d_{46}(\pi)=d_{46}(\alpha)+\epsilon_A\lmin(\beta)$. The first row gives $1+zC(z)X$ for both patterns.

For class D017, the count of $p=d_{22}$ is $p(\alpha)+(\epsilon_A+\iota(\alpha))\lmax(\beta)$. Since $p$ vanishes on increasing permutations, putting
$I=(1-z)^{-1}$ gives
\[
 F=1+zC(z)(F-I)+zIH.
\]
Solving yields
$F=C(z)+zC(z)(H-C(z))/(1-z)$.
For $p=d_{28}$, the recurrence is
$p(\pi)=p(\alpha)+(1+e(\alpha))\nu(\beta)$.
If $K$ marks $p(\pi)+e(\pi)$, then
\[
 F=1+zF+zt(C(z)-1)K,\qquad K=1+ztC(z)K.
\]
Thus $K=H$. The identity $H-1=ztC(z)H$ simplifies $F$ to the
same expression.

\smallskip
\noindent\textup{(ix)} For class D020, the count of $p=a_{95}$ is
$\epsilon_B(p(\alpha)+j(\alpha))$.
Since it vanishes on the permutation $1$,
\[
 F-C(z)=z(F-C(z))+(t-1)z^2.
\]
For $d_{254}$, the last row applies with $u=j$.
Both give $C(z)+(t-1)z^2/(1-z)$.

All patterns in Table~\ref{tab:common-series} have now been
accounted for, proving the theorem.
\end{proof}

\section{Distributional and Wilf classifications}
\label{sec:distribution}\label{sec:wilf}

In this section, we complete the equidistribution classification
of length-$2$ mesh patterns on $\A$ and determine its relationship
with the known Wilf-equivalence classification.
We also derive avoidance generating functions for four
Wilf-equivalence classes.
For a mesh pattern $p$ and $N\ge0$, let $M_N(p)=\bigl(P_{p,0}(t),\ldots,P_{p,N}(t)\bigr)$. Patterns with different $M_N$-vectors cannot be equidistributed on $\A$.

\begin{theorem}\label{thm:distribution-bounds}
The $1024$ mesh patterns of length~$2$ form exactly $91$
equidistribution classes on $\A$. The classes are listed in
Table~\ref{tab:all-distribution-classes}.
\end{theorem}
\begin{proof}
We first establish the lower bound. Starting with
$\A_0=\{\varepsilon\}$, we generate $\A_n$ for $1\le n\le5$
using the unique decomposition
$\pi=(\alpha+b)\,n\,\beta$, where
$\alpha\in\A_a$, $\beta\in\A_b$, and $a+b=n-1$.
This produces every member of $\A_n$ exactly once.

For each pair of entries of $\pi$, let $\tau$ be its relative order
and $E$ the set of cells containing no other entry of $\pi$.
The pair is an occurrence of $(\tau,R)$ if and only if $R\subseteq E$.
Summing over pairs gives each occurrence count $p(\pi)$;
summing $t^{p(\pi)}$ over $\pi\in\A_n$ then gives $P_{p,n}(t)$.
For $0\le n\le5$, the resulting counts are
\[
\begin{array}{c|rrrrrr}
 n&0&1&2&3&4&5\\ \hline
 |\A_n|&1&1&2&5&14&42\\
 \#\{M_n(p)\}&1&1&1&23&85&91.
\end{array}
\]
With $D_{132}$ as defined in Section~\ref{sec:prelim}, the $91$
distinct $M_5$-vectors give $D_{132}\ge91$.

For the upper bound, form a graph on the $1024$ patterns using
the proved equidistributions as edges. The initial relations come
from inversion, Lemma~\ref{lem:forced-empty},
Theorem~\ref{thm:universal} and its square-symmetry images,
and the equidistributions through
Theorem~\ref{thm:separator-equidistributions} together with their
inverse images. These are supplemented by the $52$ pairs in
Table~\ref{tab:tree-identities} and, for each row of
Table~\ref{tab:common-series}, by edges joining the first
representative to the others. Counting connected components as
these relations are included gives
\[
\begin{array}{l|r}
 \text{Relations included}&\text{Components}\\ \hline
 \text{Initial relations}&163\\
 \text{Together with Table~\ref{tab:tree-identities}}&111\\
 \text{Together with both tables}&91.
\end{array}
\]
Each of the $52$ pairs in Table~\ref{tab:tree-identities} joins two
previously distinct components, while the $11$ rows of
Table~\ref{tab:common-series} give $20$ further merges.

Every edge joins patterns that are equidistributed on $\A$ for every
length. Thus all patterns in a connected component are
equidistributed, and the final count gives $D_{132}\le91$.
Together with the lower bound, this proves $D_{132}=91$.
Moreover, each connected component has a single $M_5$-vector.
Since there are $91$ components and $91$ distinct vectors, the
components coincide with the groups determined by $M_5$.
These are precisely the equidistribution classes listed in
Table~\ref{tab:all-distribution-classes}.
\end{proof}

In particular, the classification determines all shading sets $R$
for which $(12,R)$ and $(21,R)$ are equidistributed on $\A$.

\begin{corollary}\label{cor:same-shading}
The patterns $[12;m]$ and $[21;m]$ are equidistributed on $\A$ for
exactly the following $48$ shading codes:
\[
\begin{gathered}
32,48,54,56,58,128,144,146,154,167,173,177,183,189,191,216,\\
227,233,243,247,249,251,253,255,292,308,316,318,358,360,390,433,\\
439,445,447,448,460,464,466,474,487,493,499,503,505,507,509,511 .
\end{gathered}
\]
\end{corollary}
\begin{proof}
These are precisely the codes for which the two patterns lie in the
same class in Table~\ref{tab:all-distribution-classes}.
\end{proof}

Since equidistribution implies Wilf equivalence, each Wilf-equivalence
class is a union of equidistribution classes.
We first relate pattern avoidance on $\Av(132)$ to that on
$\Av(231)$ using the classification of Tannock and Ulfarsson~\cite[Section~5]{TannockUlfarsson2018}.
For a mesh pattern $p$, let $\Av_n(\sigma,p)$ denote the set
of permutations of length $n$ avoiding both $\sigma$ and $p$.
Then $|\Av_n(132,p)|=[t^0]P_{p,n}(t)$.

For a length-$2$ mesh pattern $p=(\tau,R)$, define
\[
 p^{\mathrm r}=(\tau^{\mathrm r},R^{\mathrm r}),
 \qquad
 R^{\mathrm r}=\{(2-i,j):(i,j)\in R\}.
\]
Clearly, reversal sends $132$ to $231$ and satisfies
$p(\pi)=p^{\mathrm r}(\pi^{\mathrm r})$.
It therefore restricts to a bijection $\Av_n(132,p)\longrightarrow\Av_n(231,p^{\mathrm r})$ for $n\ge0$.

Tannock and Ulfarsson~\cite[Section~5]{TannockUlfarsson2018} classified
mesh patterns of length~$2$ on $\Av(231)$ into $23$ Wilf-equivalence
classes. Since $p\mapsto p^{\mathrm r}$ is a bijection on all $1024$
patterns, the reversal correspondence above transfers their
classification to $\Av(132)$. Thus there are exactly $23$
Wilf-equivalence classes on $\A$.

We now determine how the equidistribution classes
in Theorem~\ref{thm:distribution-bounds} are grouped
into Wilf-equivalence classes.
For $N\geq0$, define $Z_N(p)=\bigl([t^0]P_{p,0}(t),\ldots,
[t^0]P_{p,N}(t)\bigr)$.

\begin{proposition}\label{prop:wilf-finite}
	Two length-$2$ mesh patterns are Wilf-equivalent
	on $\A$ if and only if their $Z_5$-vectors coincide.
	Table~\ref{tab:wilf-index} gives each Wilf-equivalence
	class as a union of equidistribution classes.
\end{proposition}

\begin{proof}
	\setlength{\emergencystretch}{3em}
	Computing the constant terms of the distribution
	polynomials gives $1,1,1,5,17,23$ distinct
	$Z_N$-vectors for $N=0,1,2,3,4,5$, respectively.
	Since the known Wilf classification gives exactly
	$23$ classes, the Wilf-equivalence classes coincide
	with the classes determined by $Z_5$.
	The corresponding unions of equidistribution
	classes are listed in Table~\ref{tab:wilf-index}.
\end{proof}

The preceding classification gives $23$ Wilf-equivalence
classes of length-$2$ mesh patterns on $\A$.
We now derive explicit avoidance generating functions
for four of these classes, using the equidistribution
results in Theorem~\ref{thm:separator-equidistributions}.

\begin{corollary}\label{cor:wilf-generating-functions}
	For $j\in\{001,005,008,011\}$, let $p$ be any
	pattern in class W$j$ of Table~\ref{tab:wilf-index},
	and define $A_j(z)=\sum_{n\geq0}|\Av_n(132,p)|z^n$. Then
	\begin{align*}
		A_{001}(z)&=1+zC(z),&
		A_{005}(z)&=\frac{(1-z-z^2)C(z)}{1-z},\\
		A_{008}(z)&=\frac{(1-2z)C(z)+z}{1-z},&
		A_{011}(z)&=(1-z)C(z)+\frac{z}{1-z(C(z)-1)}.
	\end{align*}
\end{corollary}

\begin{proof}
	The four pairs in
	Theorem~\ref{thm:separator-equidistributions}
	belong to classes W011, W008, W005, and W001,
	respectively.
	Setting $q=0$ in
	\eqref{eq:separator-F12}--\eqref{eq:separator-F34}
	and using
	\[
	H(z,0)=1,\qquad
	E(z,0)=C(z)(1-z),\qquad
	S(z,0)=\frac{1}{1-z(C(z)-1)},
	\]
	we obtain the stated formulas.
	Since all patterns in a Wilf-equivalence class
	have the same avoidance generating function,
	each formula holds for every pattern in its class.
\end{proof}

\section{Further questions}\label{sec:further}

The values $D_{132}=91$ and $W_{132}=23$, established in
Section~\ref{sec:distribution}, lead to the
following questions on explicit enumeration, occurrence-preserving
bijections, and extensions to other avoidance classes.
\begin{enumerate}
 \item Determine explicit bivariate generating functions for the
 distribution classes for which the present results give only a
 recursive computation.
 \item Construct bijections preserving the number of occurrences
 for the equidistributions proved here by generating functions.
 \item Determine the distributional classification of mesh patterns
 of length~$2$ on other avoidance classes, including $\Av(123)$.
\end{enumerate}

%

\section*{Declaration of AI use}
AI tools provided assistance at all stages of the development of this paper,
including formulating conjectures, sketching and checking proofs, refining
the presentation of results, arranging the layout, and polishing the
exposition. The authors determined the overall research direction,
methodology, and design of the paper, and take full responsibility for all
statements, proofs, results, and the final content of the manuscript.

\appendix
\section{Equidistribution classes}\label{app:distribution-classes}
Each row is one equidistribution class by
Theorem~\ref{thm:distribution-bounds}. The classes are ordered by
nonincreasing size.
\begingroup\scriptsize\setlength{\tabcolsep}{2pt}\setlength{\fboxsep}{2pt}\renewcommand{\arraystretch}{1.08}
\endgroup

\section{Wilf-class index}\label{app:wilf-index}
Each row below is a full Wilf-equivalence class by
Proposition~\ref{prop:wilf-finite}. Its members are specified by the
equidistribution classes in Table~\ref{tab:all-distribution-classes}.
\begin{longtable}{@{}c c p{0.68\textwidth}@{}}\caption{The $23$ Wilf-equivalence classes as unions of equidistribution classes.}\label{tab:wilf-index}\\
\toprule Wilf class&patterns&distribution classes\\\midrule\endfirsthead\toprule Wilf class&patterns&distribution classes\\\midrule\endhead
W001&314&D001, D003, D015, D016, D018, D021, D025, D027, D028, D038, D041, D064, D068, D069, D070, D071, D073, D086, D087, D088\\
W002&176&D002, D005, D013, D031, D033, D034, D046, D047, D050, D089\\
W003&210&D004, D009, D011, D012, D017, D019, D024, D026, D030, D042, D054, D055, D056, D057, D059, D063, D078, D079, D080, D081\\
W004&64&D006, D029, D072, D074, D075, D076, D077\\
W005&38&D007, D037\\
W006&46&D008, D023, D048\\
W007&32&D010, D032\\
W008&36&D014, D036, D065, D082\\
W009&18&D020, D049\\
W010&32&D022, D043, D058, D060, D061, D067\\
W011&8&D035\\
W012&6&D039\\
W013&6&D040\\
W014&8&D044, D045\\
W015&4&D051\\
W016&4&D052\\
W017&4&D053\\
W018&8&D062, D066\\
W019&2&D083\\
W020&2&D084\\
W021&2&D085\\
W022&2&D090\\
W023&2&D091\\
\bottomrule\end{longtable}

\end{document}